\documentclass[reqno]{amsart}

\usepackage{amssymb}
\usepackage{mathtools}
\usepackage{a4wide,amsmath}
\usepackage{mathrsfs}
\usepackage{amsthm}
\usepackage{enumerate}
\usepackage[T1]{fontenc}
\usepackage[utf8]{inputenc}
\usepackage{lmodern}
\usepackage{hyperref}
\hypersetup{hidelinks}
\numberwithin{equation}{section}
\numberwithin{figure}{section}
\numberwithin{table}{section}
\long\def\MSC#1\EndMSC{\def\arg{#1}\ifx\arg\empty\relax\else
	{\narrower\noindent%
		{2020 Mathematics Subject Classification}: #1\par} \fi}
\long\def\KEY#1\EndKEY{\def\arg{#1}\ifx\arg\empty\relax\else
	{\narrower\noindent%
		Keywords: #1\par} \fi}

\theoremstyle{plain}
\newtheorem{theorem}{Theorem}[section]
\newtheorem{lemma}[theorem]{Lemma}
\newtheorem{proposition}[theorem]{Proposition}

\theoremstyle{definition}

\theoremstyle{remark}
\newtheorem{remark}[theorem]{Remark}

\newcommand{\norm}[1]{\lVert#1\rVert}
\newcommand{\abs}[1]{\lvert#1\rvert}
\newcommand{\inner}[1]{\langle#1\rangle}
\newcommand{\mspan}{\mathop{\textup{span}}}
\newcommand{\essinf}{\mathop{\textup{ess\,inf}}}
\newcommand{\sgn}{\mathop{\textup{sgn}}}

\newcommand{\I}{\mathrm{i}}
\newcommand{\e}{\mathrm{e}}
\newcommand{\di}{\mathrm{d}}
\newcommand{\DLambda}{\textup{D}\mkern-1.5mu \Lambda}
\newcommand{\R}{\mathbb{R}}
\newcommand{\N}{\mathbb{N}}
\newcommand{\C}{\mathbb{C}}
\newcommand{\Z}{\mathbb{Z}}
\newcommand{\redel}{\mathop{\textup{Re}}}

\begin{document}
	\title[Sharp exhaustive Lipschitz stability]{Sharp exhaustive Lipschitz stability for a linearized Calder\'on problem}

	\author[H.~Garde]{Henrik Garde}
	\address[H.~Garde]{Department of Mathematics, Aarhus University, Ny Munkegade 118, 8000 Aarhus C, Denmark.}
	\email{garde@math.au.dk}

	\author[N.~Hyv\"onen]{Nuutti Hyv\"onen}
	\address[N.~Hyv\"onen]{Department of Mathematics and Systems Analysis, Aalto University, P.O. Box~11100, 00076 Helsinki, Finland.}
	\email{nuutti.hyvonen@aalto.fi}

	\begin{abstract}
		We prove sharp Lipschitz stability for a two-dimensional linearized Calder\'on problem at the unit conductivity, with the Neumann-to-Dirichlet data measured in the Hilbert--Schmidt norm. On the unit disk, for every $K\in\mathbb{N}_0$, the stability is proven for perturbations in the infinite-dimensional space $\mathcal{W}_K$ of $L^2$ polyharmonic functions of order $K+1$, with the optimal stability constant determined by the smallest eigenvalue of a Hilbert matrix. This Lipschitz stability is exhaustive in the sense that the spaces $\mathcal{W}_K$ are nested and have dense union in all of $L^2$. We also establish stability from finitely many Fourier measurements under an angular truncation, with explicit measurement counts and a stability constant independent of the angular cutoff. The estimates extend by conformal pullback to bounded simply connected $C^{1,\alpha}$ domains.
	\end{abstract}
	\maketitle

	\KEY
	Linearized Calder\'on problem, Lipschitz stability, Zernike basis, Hilbert matrix, polyharmonic functions.
	\EndKEY

	\MSC
	35R30, 35R25, 33C45.
	\EndMSC

	\tableofcontents

	\section{Introduction}\label{sec:intro}

	Calder\'on's problem asks whether the coefficient $\gamma$ in the conductivity equation
	\begin{equation*}
		-\nabla\cdot(\gamma\nabla u)=0
	\end{equation*}
	can be determined from boundary measurements of current and voltage~\cite{Calderon1980}. Let $D\subset\R^2\simeq\C$ be the unit disk and let $\Lambda(\gamma)$ denote the associated Neumann-to-Dirichlet (ND) map. We study the linearized Calder\'on problem at the unit conductivity, that is, the recovery of a complex-valued perturbation $\eta$ from $F\eta$, where $F = \DLambda(1)$ is extended to
	\begin{equation*}
		F\colon L^2(D)\to\mathscr{L}_{\textup{HS}}(L^2_\diamond(\partial D)).
	\end{equation*}
	Here $L^2_\diamond(\partial D)$ is the space of square-integrable boundary currents with zero mean, and $\mathscr{L}_{\textup{HS}}$ denotes the Hilbert--Schmidt operators. The boundedness of this extension was established in~\cite{BHH}. Our aim is to demonstrate that $\eta$ depends Lipschitz continuously on $F\eta$ when the perturbation is restricted to suitable infinite-dimensional subspaces of $L^2(D)$, and to determine the optimal constant in the corresponding stability estimate. Although the analysis is performed in the unit disk, the results generalize to bounded simply connected $C^{1,\alpha}$ domains.

	For $K\in\N_0$, consider the space of square-integrable polyharmonic functions of order $K+1$
	\begin{equation}\label{eq:WK-polyharmonic}
		\mathcal{W}_K=\{\,\eta\in L^2(D)\mid\Delta^{K+1}\eta=0\text{ in }\mathcal{D}'(D)\,\}.
	\end{equation}
	No boundary conditions are imposed on $\eta$. These spaces are closed and infinite-dimensional, and they form an exhaustive family: they are nested and their union is dense in $L^2(D)$. Equivalently, $\mathcal{W}_K$ is the closed span of the Zernike basis functions with arbitrary angular indices and radial indices at most $K$; this characterization is proved in Proposition~\ref{prop:polyharmonic}. Lipschitz stability was previously proved on subsets of these spaces under a sign condition on the Zernike coefficients~\cite{GH}. Our first result removes that condition and determines the optimal constant.

	Let $H_K$ be the $(K+1)\times(K+1)$ Hilbert matrix and denote its smallest eigenvalue by $h_K$:
	\begin{equation}\label{eq:Hilbert}
		H_K=\Bigl[\frac1{k+k'+1}\Bigr]_{k,k'=0}^K \qquad\text{and}\qquad h_K=\lambda_{\min}(H_K).
	\end{equation}
	\begin{samepage}
		\begin{theorem}[Sharp Lipschitz stability]\label{thm:stability}
			For every $K\in\N_0$,
			\begin{equation}\label{eq:stability}
				\norm{\eta}_{L^2(D)}\leq C_K^{\mathrm{opt}}\norm{F\eta}_{\mathscr{L}_{\textup{HS}}(L^2_\diamond(\partial D))},\qquad\eta\in\mathcal{W}_K,
			\end{equation}
			with the optimal constant
			\begin{equation}\label{eq:optimal}
				C_K^{\mathrm{opt}}=\sqrt{\frac{\pi}{2h_K}}.
			\end{equation}
			The constant is unchanged if the perturbations are required to be real-valued. Equality in~\eqref{eq:stability} holds only for $\eta=0$.
		\end{theorem}
	\end{samepage}

	The dependence of $C_K^{\mathrm{opt}}$ on $K$, including its precise asymptotics, is described in Proposition~\ref{prop:asymptotic}. In particular, the optimal constant grows exponentially in $K$.

	The Hilbert--Schmidt norm in~\eqref{eq:stability} cannot be replaced by the operator norm, not even for $K=0$: according to Proposition~\ref{prop:operator-norm}, there exist real-valued harmonic polynomials of unit $L^2(D)$ norm whose data tend to zero in the operator norm of $\mathscr{L}(L^2_\diamond(\partial D))$.

	Our second result considers a finite number of boundary measurements. To this end, let $\mathcal{W}_{K,L}\subset\mathcal{W}_K$ consist of the perturbations whose angular Fourier coefficients vanish for indices $\abs{j}>L$. Let $Q_M$ be the orthogonal projection in $L^2_\diamond(\partial D)$ onto $\mspan\{\,\e^{\I m\theta}\mid0<\abs{m}\leq M\,\}$.
	\begin{theorem}[Finite Fourier measurements]\label{thm:finite}
		For every $K\in\N_0$, there exists $B_K>0$ such that, for all $L\in\N_0$ and $M\in\N$ satisfying
		\begin{equation}\label{eq:finite-cutoff}
			M\geq2L+K+1,
		\end{equation}
		one has
		\begin{equation}\label{eq:finite-stability}
			\norm{\eta}_{L^2(D)}\leq B_K\norm{Q_M(F\eta)Q_M}_{\mathscr{L}_{\textup{HS}}(L^2_\diamond(\partial D))},\qquad\eta\in\mathcal{W}_{K,L}.
		\end{equation}
	\end{theorem}
	Note that the estimate \eqref{eq:finite-stability} uses $2M$ Fourier current patterns and their voltage coefficients in the same modes, with a stability constant independent of the angular cutoff $L$. An explicit choice of $B_K$ is given in~\eqref{eq:finite-B}. 

	Both stability estimates extend by conformal pullback to bounded simply connected $C^{1,\alpha}$ domains, $0<\alpha<1$, with the help of the boundary regularity of Riemann maps provided by the Kellogg--Warschawski theorem~\cite{Pommerenke1992,Warschawski1932}; see section~\ref{sec:generalizations}.

	Let us briefly outline the proof of Theorem~\ref{thm:stability}. Expanding the perturbation in the Zernike basis decouples the angular frequencies in the data, which reduces the stability analysis to the study of the smallest eigenvalues of positive definite Gram matrices $G_l\in\R^{(K+1)\times(K+1)}$, where $l\in\N_0$ is the absolute value of the angular frequency. These matrices converge to $\pi^{-1}H_K$ as $l\to\infty$. For a fixed $K$, the positive definiteness and convergence already give a Lipschitz estimate. The limit forces $C_K^{\mathrm{opt}}\geq\sqrt{\pi/(2h_K)}$, but a finite angular frequency could, in principle, require a larger constant. The central estimate in Proposition~\ref{prop:sharp-block} rules out this possibility:
	\begin{equation*}
		\lambda_{\min}(G_l)>\frac{h_K}{\pi},\qquad l\in\N_0.
	\end{equation*}
	Its proof is based on a weighted norm inequality for polynomials, which is established with the help of positive kernels. When combined with a lower bound defined by the Hilbert matrix, this inequality controls arbitrary cancellations between the radial levels of the Zernike basis by the same constant $h_K$ that governs the limiting matrix. Consequently, the high-frequency limit determines the exact stability constant, although no nonzero perturbation attains equality. Theorem~\ref{thm:finite} follows from a separate estimate.

	\subsection{Previous work}

	Calder\'on~\cite{Calderon1980} proved injectivity of the linearized conductivity problem for bounded perturbations. Partial data and related linearized results have subsequently been established in~\cite{Ferreira2009,Ferreira2020,Sjostrand2016}. For the nonlinear problem, logarithmic conditional stability and exponential instability are classical features of general infinite-dimensional conductivity classes~\cite{Alessandrini1988,Mandache2001,Koch2021}; see also the surveys~\cite{Borcea2002a,Uhlmann2009}. Lipschitz estimates are available under finite-dimensional a priori assumptions, including piecewise constant or piecewise linear conductivities~\cite{Alessandrini2005,Alessandrini2017}. Finite-measurement versions have been studied, for example, in~\cite{Alberti2019,Alberti2020,Alberti2022,Harrach_2019}.

	The direct antecedent of the present work is~\cite{GH}, which introduced the Zernike levels $\mathcal{H}_k$ (cf.~\eqref{eq:Hk}) and proved Lipschitz stability on each level, as well as on subsets of their finite sums satisfying a sign condition (cf.~\eqref{eq:Ak}). The corresponding reconstruction method was implemented in~\cite{AGHH} and extended to three dimensions in~\cite{Garde2025}. The Hilbert--Schmidt continuity result of~\cite{BHH} shows that the linearized forward map is bounded on the whole of $L^2(D)$ in the same Hilbert-space setting as considered in this work. Related infinite-dimensional stability for the nonlinear problem was obtained in~\cite{GHH}, under a decay assumption and a sign condition. Our result concerns the full linear spaces $\mathcal{W}_K$ and allows arbitrary cancellation between their radial levels.

	The Zernike basis was used earlier in numerical studies of linearized impedance tomography~\cite{Allers91}, and the radial moment formulation is closely related to inversion by M\"untz--Legendre polynomials~\cite{Kindermann2017}. Hilbert matrices enter as Gram matrices of monomials, a connection also encountered in the Hausdorff moment problem~\cite{Gerth2021}. The estimate proved here shows that the smallest eigenvalue of the limiting Hilbert matrix determines the exact stability constant on each space $\mathcal{W}_K$.

	\subsection{Organization of the paper}\label{sec:organization}

	Section~\ref{sec:setting} introduces the forward map in subsection~\ref{sec:forward} and the polyharmonic perturbation spaces with their Zernike characterization in subsection~\ref{sec:polyharmonic}. Section~\ref{sec:blocks} derives the radial moment formulas and angular decomposition in subsection~\ref{sec:matrix}, and the limiting Hilbert matrix in subsection~\ref{sec:gram-limit}.

	Section~\ref{sec:stability} proves Theorem~\ref{thm:stability} in subsection~\ref{sec:sharp}, using the weighted polynomial norm estimates of subsection~\ref{sec:polynomial-estimates}. Subsections~\ref{sec:operator-norm}--\ref{sec:asymptotic} present the operator norm counterexample, study the normal operator of the restriction of $F$ to $\mathcal{W}_K$, and investigate the asymptotics of the optimal constant, respectively. Section~\ref{sec:finite} proves Theorem~\ref{thm:finite} and discusses measurement counts and approximation of the sharp constant by finite Fourier data.

	Section~\ref{sec:generalizations} extends the results to general domains. Subsections~\ref{sec:conformal}--\ref{sec:weighted} treat conformal norm comparisons, finitely many transformed currents, and an exact weighted formulation, respectively. Appendix~\ref{app:generating} proves the binomial generating identity used to construct the positive kernels for the norm estimates in subsection~\ref{sec:polynomial-estimates}. Appendix~\ref{app:finite} bounds the norms of the radial coefficient vectors in terms of finitely many Fourier measurements, providing the estimate used in section~\ref{sec:finite} to prove Theorem~\ref{thm:finite}.
	
	\subsection{Notation}
	
	We use complex-valued function spaces unless otherwise indicated, and write $\N_0=\N\cup\{0\}$. All inner products are linear in the first argument. We denote the $L^2(\partial D)$ inner product by $\inner{\, \cdot \, , \, \cdot \, }$ and the Euclidean norm by $\abs{\,\cdot\,}$. The notation $\mathscr{L}(X,Y)$ denotes the bounded linear operators between Banach spaces $X$ and $Y$, with $\mathscr{L}(X)=\mathscr{L}(X,X)$, and $\mathscr{L}_{\textup{HS}}(X)$ denotes the Hilbert--Schmidt operators on a Hilbert space $X$. 

	\section{Setting and perturbation spaces}\label{sec:setting}

	This section first recalls the definition of the linearized forward map and then characterizes the perturbation spaces~\eqref{eq:WK-polyharmonic} with the help of the Zernike basis. The previous stability result of~\cite{GH} is also recalled for comparison.

	\subsection{The forward map}\label{sec:forward}

	Let $\gamma\in L^\infty(D;\R)$ satisfy $\essinf\gamma>0$. For a mean-free current density
	\begin{equation*}
		f\in L^2_\diamond(\partial D)=\{\,g\in L^2(\partial D)\mid\inner{g,1} = 0\,\},
	\end{equation*}
	the conductivity equation reads
	\begin{equation}\label{eq:cond}
		-\nabla\cdot(\gamma\nabla u)=0\text{ in }D,\qquad\gamma\partial_\nu u=f\text{ on }\partial D,
	\end{equation}
	where $\nu$ is the exterior unit normal. The Lax--Milgram lemma yields a unique weak solution $u=u_f^\gamma\in H^1_\diamond(D)$, where the $\diamond$-subscript indicates a mean-free boundary trace. The ND map $\Lambda(\gamma)\in\mathscr{L}(L^2_\diamond(\partial D))$ is defined by $\Lambda(\gamma)f=u_f^\gamma|_{\partial D}$. Its Fr\'echet derivative with respect to the conductivity, for complex-valued $L^\infty(D)$ perturbations, is characterized by
	\begin{equation}\label{eq:Fgamma}
		\inner{(F_\gamma\eta)f,g}=-\int_D\eta\nabla u_f^\gamma\cdot\overline{\nabla u_g^\gamma}\,\di x,\qquad f,g\in L^2_\diamond(\partial D),
	\end{equation}
	where $F_\gamma=\DLambda(\gamma)$; see, for example,~\cite{GH,Garde2022a}.

	Throughout the analysis on $D$, the background conductivity is $\gamma\equiv 1$. We use the following result to admit square-integrable perturbations and to pass to limits in their Zernike expansions.
	\begin{proposition}[{\cite[Theorem~2.1]{BHH}}]\label{prop:continuity}
		The derivative $F_1$ has a unique bounded extension
		\begin{equation*}
			F\in\mathscr{L}\bigl(L^2(D),\mathscr{L}_{\textup{HS}}(L^2_\diamond(\partial D))\bigr),
		\end{equation*}
		and this extension satisfies~\eqref{eq:Fgamma} with $\gamma\equiv1$ for every $\eta\in L^2(D)$.
	\end{proposition}
	It is this extension $F$ that is investigated throughout this paper.

	\subsection{Polyharmonic perturbations}\label{sec:polyharmonic}

	The space $\mathcal{W}_0$ in~\eqref{eq:WK-polyharmonic} is the harmonic Bergman space, and $\mathcal{W}_K$ consists of the square-integrable polyharmonic functions of order $K+1$, without boundary conditions. The following characterization identifies these spaces with the finite sums of Zernike levels considered in~\cite{GH}.

	In polar coordinates $z=r\e^{\I\theta}$, and with indices $j\in\Z$ and $k\in\N_0$, the Zernike basis functions are
	\begin{equation}\label{eq:zernike}
		\psi_{j,k}(r\e^{\I\theta}) = a_{\abs{j},k}R^{\abs{j}}_{\abs{j}+2k}(r)\e^{\I j\theta} \qquad\text{with}\qquad a_{\abs{j},k}=\sqrt{\frac{\abs{j}+2k+1}{\pi}}.
	\end{equation}
	They form an orthonormal basis of $L^2(D)$~\cite[section~4.1]{GH}, where $a_{\abs{j},k}$ are the normalization constants. The radial parts $R^{\abs{j}}_{\abs{j}+2k}$ are polynomials that have an explicit representation (see e.g.~\cite{GH,GHH}). However, in this article we will only require the following characterization in terms of Jacobi polynomials~\cite[Eq.~\href{https://dlmf.nist.gov/18.37.E1}{(18.37.1)} and \href{https://dlmf.nist.gov/18.6.T1}{Table~18.6.1}]{DLMF}:
	\begin{equation}\label{eq:jacobi}
		R^l_{l+2k}(r)=r^lP_k^{(0,l)}(2r^2-1), \qquad l,k\in\N_0,
	\end{equation}
	where $P_k^{(0,l)}$ is the Jacobi polynomial of degree $k$ normalized by $P_k^{(0,l)}(1)=1$.

	The following proposition characterizes $\mathcal{W}_K$ in terms of the Zernike basis and demonstrates that these subspaces exhaust $L^2(D)$.
	\begin{proposition}\label{prop:polyharmonic}
		For every $K\in\N_0$,
		\begin{equation}\label{eq:WK-Zernike}
			\mathcal{W}_K=\overline{\mspan\{\,\psi_{j,k}\mid j\in\Z,\ 0\leq k\leq K\,\}}^{L^2(D)}.
		\end{equation}
		The spaces $\mathcal{W}_K$ are closed, infinite-dimensional and nested, and their union is dense in $L^2(D)$.
	\end{proposition}
	\begin{proof}
		Since distributional differentiation is continuous under $L^2$ convergence, $\mathcal{W}_K$ is closed as the distributional kernel of $\Delta^{K+1}$ in $L^2(D)$.
        
        For a fixed $j\in\Z$, set $l=\abs{j}$. The degree and the linear independence of the Jacobi polynomials in~\eqref{eq:jacobi} give
		\begin{equation*}
			\mspan\{\,\psi_{j,k}\mid 0\leq k\leq K\,\}=\mspan\{\,r^{l+2q}\e^{\I j\theta}\mid 0\leq q\leq K\,\}.
		\end{equation*}
		Since $r^l\e^{\I j\theta}$ is harmonic and
		\begin{equation*}
			\Delta(r^{l+2q}\e^{\I j\theta})=4q(l+q)r^{l+2q-2}\e^{\I j\theta}, \qquad q\geq1,
		\end{equation*}
		the right-hand side of~\eqref{eq:WK-Zernike} is contained in $\mathcal{W}_K$.

		Conversely, let $\eta\in\mathcal{W}_K$. Interior elliptic regularity and the Almansi representation~\cite[section~2.2]{BorichevHedenmalm2014} give $\eta(z)=\sum_{q=0}^K\abs{z}^{2q}w_q(z)$ with $w_q$ harmonic in $D$. The $j$th angular Fourier component of each $w_q$ is a constant multiple of $r^{l}\e^{\I j\theta}$. Hence the $j$th angular component of $\eta$ lies in $\mspan\{\,\psi_{j,k}\mid 0\leq k\leq K\,\}$. Since the angular Fourier truncations of $\eta$ converge to $\eta$ in $L^2(D)$, this proves the reverse inclusion. Take note that the argument does not require the harmonic functions $w_q$ to be square-integrable.

		Finally, nestedness and infinite dimensionality follow from~\eqref{eq:WK-Zernike}, while density of the union follows from completeness of the Zernike basis.
	\end{proof}

	As in~\cite{GH}, define the mutually orthogonal Zernike levels
	\begin{equation}\label{eq:Hk}
		\mathcal{H}_k=\overline{\mspan\{\,\psi_{j,k}\mid j\in\Z\,\}}^{L^2(D)} \qquad\text{such that}\qquad \mathcal{W}_K=\bigoplus_{k=0}^K\mathcal{H}_k.
	\end{equation}
	For $\eta\in\mathcal{W}_K$, let $c_{j,k}(\eta)=\inner{\eta,\psi_{j,k}}_{L^2(D)}$ and $c_j(\eta)=(c_{j,0}(\eta),\ldots,c_{j,K}(\eta))^\top\in\C^{K+1}$. Then
	\begin{equation}\label{eq:parseval}
		\eta=\sum_{j\in\Z}\sum_{k=0}^Kc_{j,k}(\eta)\psi_{j,k} \qquad\text{with norm}\qquad \norm{\eta}_{L^2(D)}^2=\sum_{j\in\Z}\abs{c_j(\eta)}^2,
	\end{equation}
	where the series for $\eta$ converges in $L^2(D)$. Thus the polyharmonic order bounds the radial index while allowing every angular frequency.

	For comparison with the results below, we recall the sign condition used in~\cite{GH}. Define
	\begin{equation}\label{eq:Ak}
		\mathcal{A}_K=\bigl\{\,\eta\in\mathcal{W}_K\mid\redel\bigl(c_{j,k}(\eta)\overline{c_{j,k'}(\eta)}\bigr)\geq0\text{ for all }j\in\Z,\ k,k'\in\{0,\dots,K\}\,\bigr\}.
	\end{equation}
	This set contains each of $\mathcal{H}_0,\ldots,\mathcal{H}_K$, but is not a linear subspace when $K\geq1$.
	\begin{theorem}[{\cite[Theorem~1.4]{GH}}]\label{thm:GH}
		For every $K\in\N_0$ and $\eta\in\mathcal{A}_K$,
		\begin{equation*}
			\norm{\eta}_{L^2(D)}\leq\sqrt{2\pi}\binom{2K}{K}\norm{F\eta}_{\mathscr{L}_{\textup{HS}}(L^2_\diamond(\partial D))}.
		\end{equation*}
		For $K=0$, the factor $\sqrt{2\pi}$ can be replaced by $\sqrt\pi$.
	\end{theorem}

	The sign condition prevents cancellation between radial coefficients sharing an angular frequency. Theorem~\ref{thm:stability} controls this on the whole of $\mathcal{W}_K$, leading to Lipschitz stability on increasing and exhaustive subspaces.

	\section{Angular decomposition}
	\label{sec:blocks}

	In this section, we demonstrate that expanding the perturbation in the Zernike basis decouples the angular frequencies in the Hilbert--Schmidt norm of the data, which reduces the stability analysis to a family of Gram matrices indexed by the angular frequency. These matrices are then shown to converge to a multiple of the Hilbert matrix at high angular frequencies.

	\subsection{Matrix elements and radial moments}
	\label{sec:matrix}
	Let
	\begin{equation}\label{eq:fourier}
		f_m(\e^{\I\theta})=\frac1{\sqrt{2\pi}}\e^{\I m\theta},\qquad m\in\Z' = \Z\setminus\{0\},
	\end{equation}
	be the orthonormal Fourier basis of $L^2_\diamond(\partial D)$. For $m\in\Z'$, the solution of~\eqref{eq:cond} for $\gamma\equiv1$ and $f=f_m$ is
	\begin{equation*}
		u_{f_m}^1(r\e^{\I\theta}) = \frac{r^{|m|} \e^{\I m \theta}}{\sqrt{2\pi}\,|m|},
	\end{equation*}
	since this function is harmonic in $D$, its radial derivative on $\partial D$ equals $f_m$, and its trace is mean-free. Expressing the gradients in polar coordinates, that is, using $\nabla u\cdot \overline{\nabla v} = \partial_r u \, \overline{\partial_r v} + r^{-2} \partial_\theta u\, \overline{\partial_\theta v}$, a direct calculation gives~\cite{GH}
	\begin{equation}\label{eq:gradientproduct}
		\nabla u_{f_m}^1 \cdot \overline{\nabla u_{f_n}^1}
		= \frac{1+\sgn(m)\sgn(n)}{2\pi}\, r^{|m|+|n|-2} \e^{\I(m-n)\theta}, \qquad m,n\in\Z'.
	\end{equation}
	Choosing $f=f_m$ and $g=f_n$ in \eqref{eq:Fgamma} and relying on Proposition~\ref{prop:continuity}, we deduce that
	\begin{equation}\label{eq:elements}
		\langle (F\eta)f_m,f_n\rangle
		=-\frac{1+\sgn(m)\sgn(n)}{2\pi}\int_D\eta\,r^{|m|+|n|-2}\e^{\I(m-n)\theta}\,\di x
		\qquad\text{for all }\eta\in L^2(D).
	\end{equation}
	For $\eta=\psi_{j,k}$, the angular part of the integral in~\eqref{eq:elements} vanishes if $n-m\neq j$, and the prefactor vanishes if $mn<0$. Thus, the matrix elements of $F\psi_{j,k}$ with respect to the Fourier basis can be nonzero only when $n-m=j$ and $mn>0$. In particular, distinct angular frequencies of a perturbation contribute to distinct diagonals of the infinite matrix representing the data.

	The angular decoupling and the resulting triangular matrix representation are described explicitly in \cite[section~3.2]{AGHH}, building on \cite{GH}; see also~\cite{Kindermann2017} for a related earlier approach based on M\"untz--Legendre polynomials, which correspond to the radial functions in~\eqref{eq:jacobi} after the substitution $x=r^2$. The following moment identity is equivalent to the matrix element formula in \cite[Eq.~(4.5)]{GH} and \cite[Eq.~(10)]{AGHH}. We recall a derivation using the Jacobi polynomials to fix the normalization.

	\begin{lemma}\label{lem:moment}
		For $l,k\in\N_0$ and $n\in\N$,
		\begin{equation}\label{eq:moment}
			2 \int_0^1 R^l_{l+2k}(r)\,r^{2n+l-1} \,\di r
			=\frac1{n+l} \prod_{s=1}^k \frac{n-s}{n+l+s},
		\end{equation}
		where an empty product is interpreted as one. In particular, the integral vanishes if $n\leq k$.
	\end{lemma}
	\begin{proof}
		By~\eqref{eq:jacobi} and the change of variables $x=r^2$, the left-hand side of~\eqref{eq:moment} equals
		\begin{equation*}
			\int_0^1 x^{n+l-1}P_k^{(0,l)}(2x-1)\,\di x.
		\end{equation*}
		Rodrigues' formula for the Jacobi polynomials~\cite[Eq.~\href{https://dlmf.nist.gov/18.5.E5}{(18.5.5)} and \href{https://dlmf.nist.gov/18.5.T1}{Table~18.5.1}]{DLMF},
		\begin{equation*}
			(1-z)^\alpha (1+z)^\beta P_k^{(\alpha,\beta)}(z) = \frac{(-1)^k}{2^kk!} \frac{\di^k}{\di z^k} \bigl( (1-z)^{\alpha+k} (1+z)^{\beta+k}\bigr),
		\end{equation*}
		reads for $\alpha=0$, $\beta=l$ and $z=2x-1$ as
		\begin{equation*}
			x^l P_k^{(0,l)}(2x-1)=\frac1{k!} \frac{\di^k}{\di x^k} \bigl( x^{l+k} (x-1)^k \bigr).
		\end{equation*}
		Hence, integrating by parts $k$ times leads to
		\begin{equation}\label{eq:part_int}
			\begin{aligned}
				\int_0^1 x^{n+l-1} P_k^{(0,l)}(2x-1) \,\di x
				&=\frac1{k!} \int_0^1 x^{n-1} \, \frac{\di^k}{\di x^k} \bigl(x^{l+k} (x-1)^k\bigr) \,\di x  \\[1mm]
				&=\frac{(-1)^k}{k!} \int_0^1 \Bigl(\frac{\di^k}{\di x^k} x^{n-1} \Bigr) x^{l+k}(x-1)^k \,\di x,
			\end{aligned}
		\end{equation}
		where the boundary terms vanish because $x^{l+k}(x-1)^k$ has zeros of order at least $k$ at both endpoints of the integration interval.

		If $n\leq k$, the $k$th derivative of $x^{n-1}$ in \eqref{eq:part_int} vanishes identically, which is in line with~\eqref{eq:moment} as the product on its right-hand side then contains a vanishing factor. Otherwise, the $k$th derivative of $x^{n-1}$ is $(n-1) \cdots(n-k) \, x^{n-k-1}$ and the integral equals
		\begin{equation*}
			\frac{(n-1) \cdots(n-k)}{k!} \int_0^1 x^{n+l-1}(1-x)^k \,\di x
			= \frac{(n-1) \cdots (n-k)}{(n+l) (n+l+1) \cdots (n+l+k)},
		\end{equation*}
		where the last step follows from Euler's beta integral~\cite[Eq.~\href{https://dlmf.nist.gov/5.12.E1}{(5.12.1)}]{DLMF}
		\begin{equation*}
			\int_0^1 x^{a-1} (1-x)^{b-1} \,\di x = \frac{(a-1)!\,(b-1)!}{(a+b-1)!}, \qquad a,b\in\N.
		\end{equation*}
		This completes the proof.
	\end{proof}

	For $l,k\in\N_0$, we introduce the rational functions
	\begin{equation}\label{eq:p}
		p_{l,k}(n) = \prod_{s=1}^k \frac{n-s}{n+l+s}, \qquad n\in\N.
	\end{equation}
	Note that $0\leq p_{l,k}(n)\leq1$ for all $n \in \N$: the product vanishes for $n \leq k$, and otherwise all its factors are positive and at most one. Lemma~\ref{lem:moment} enables writing the nontrivial matrix elements of $F\psi_{j,k}$ explicitly. To this end, let $j \in \Z$ and $k \in \N_0$, and assume that $m, n \in \Z'$ satisfy $n-m = j$ and $mn > 0$. Denoting $l = |j|$ and $q = \min\{|m|,|n|\}$, we have $|m| + |n| = 2q + l$, and thus \eqref{eq:elements}, \eqref{eq:zernike} and \eqref{eq:moment} yield
	\begin{equation}\label{eq:element-formula}
		\langle (F\psi_{j,k})f_m, f_n \rangle
		= -2a_{\abs{j},k} \int_0^1 R^l_{l+2k}(r) \, r^{2q+l-1} \,\di r
		= -\frac{a_{\abs{j},k}}{q+l} \, p_{l,k}(q).
	\end{equation}

	Motivated by~\eqref{eq:element-formula} and the underlying idea of expanding $\eta$ in the Zernike basis, we define for each $l\in\N_0$ the operator $A_l \colon \C^{K+1} \to \ell^2(\N)$ and its Gram matrix $G_l \in \R^{(K+1)\times(K+1)}$ via
	\begin{equation}\label{eq:A}
		(A_lc)_n=-\frac1{n+l}\sum_{k=0}^K a_{l,k}p_{l,k}(n)c_k,\qquad n\in\N
	\end{equation}
	and
	\begin{equation}\label{eq:G}
		G_l=A_l^*A_l \qquad\text{with}\qquad [G_l]_{k,k'}=a_{l,k}a_{l,k'}\sum_{n=1}^{\infty}\frac{p_{l,k}(n)p_{l,k'}(n)}{(n+l)^2},\qquad k,k' \in  \{0, \dots, K\}.
	\end{equation}
	The sequence $A_lc$ is square summable and the series in~\eqref{eq:G} converges absolutely because $0\leq p_{l,k}\leq1$. The matrix $G_l$ is symmetric and positive semidefinite, and it satisfies $c^*G_lc=\|A_lc\|_{\ell^2(\N)}^2$ for all $c\in\C^{K+1}$. In the following we will interpret $A_l$ as an infinite matrix, with $K+1$ columns and infinitely many rows. Note that the dependence of $A_l$ and $G_l$ on $K$ is suppressed in the notation. 

	The following proposition expresses the Hilbert--Schmidt norm of $F\eta$ with respect to the angular frequency. Notice that the first equality in~\eqref{eq:HSblock} is essentially the same as the identity at the beginning of the proof of \cite[Lemma~3.1]{BHH}, but we include its short proof for completeness.

	\begin{proposition}\label{prop:block}
		Let $K\in\N_0$. For all $\eta\in\mathcal W_K$,
		\begin{equation}\label{eq:HSblock}
			\|F\eta\|_{\mathscr{L}_{\textup{HS}}(L^2_\diamond(\partial D))}^2
			=  2\sum_{j\in\Z} \|A_{|j|} c_j(\eta) \|_{\ell^2(\N)}^2
			= 2\sum_{j\in\Z} c_j(\eta)^* G_{|j|} c_j(\eta).
		\end{equation}
		Moreover, $G_l$ is positive definite for every $l \in \N_0$.
	\end{proposition}
	\begin{proof}
		Let $\eta \in \mathcal W_K$ be arbitrary. Since $\{f_m\}_{m \in \Z'}$ is an orthonormal basis of $L^2_\diamond(\partial D)$,
		\begin{equation}\label{eq:HSsum}
			\|F\eta\|_{\mathscr{L}_{\textup{HS}}(L^2_\diamond(\partial D))}^2 = \sum_{m,n\in\Z'} \big|\langle (F\eta)f_m, f_n \rangle \big|^2.
		\end{equation}
		Fix $m,n \in \Z'$ and denote $j = n - m$. By Proposition~\ref{prop:continuity}, the mapping $\eta \mapsto \langle (F\eta)f_m, f_n \rangle$ is a bounded linear functional on $L^2(D)$, and it can thus be applied termwise to the expansion in~\eqref{eq:parseval}. According to the discussion following~\eqref{eq:elements}, only the terms with the angular index $j$ may contribute, that is,
		\begin{equation*}
			\langle (F\eta)f_m, f_n \rangle = \sum_{k=0}^K c_{j,k}(\eta) \, \langle (F\psi_{j,k})f_m, f_n \rangle.
		\end{equation*}
		If $mn < 0$, the right-hand side vanishes. If $mn > 0$ and $q = \min\{|m|,|n|\}$, it follows from~\eqref{eq:element-formula} and~\eqref{eq:A} that
		\begin{equation}\label{eq:element-block}
			\langle (F\eta)f_m, f_n \rangle
			= -\frac{1}{q+|j|} \sum_{k=0}^K a_{|j|,k} \, p_{|j|,k}(q) \, c_{j,k}(\eta)
			= \bigl( A_{|j|} c_j(\eta) \bigr)_q.
		\end{equation}
		For given $j \in \Z$ and $q \in \N$, there are exactly two pairs $(m,n) \in \Z'\times\Z'$ that satisfy $n-m = j$, $mn > 0$ and $\min\{|m|,|n|\}=q$: one with positive indices and the other with negative indices. To be precise, these pairs are $(q,q+j)$ and $(-q-j, -q)$ if $j \geq 0$, and $(q + |j|, q)$ and $(-q, -q-|j|)$ if $j < 0$. Reorganizing the sum in~\eqref{eq:HSsum} with respect to $j$ and $q$, we thus arrive at
		\begin{equation*}
			\|F\eta\|_{\mathscr{L}_{\textup{HS}}(L^2_\diamond(\partial D))}^2
			= 2\sum_{j\in\Z} \sum_{q=1}^\infty \big| \bigl( A_{|j|} c_j(\eta) \bigr)_q \big|^2
			= 2 \sum_{j\in\Z} \|A_{|j|} c_j(\eta) \|_{\ell^2(\N)}^2,
		\end{equation*}
		which is the first equality in~\eqref{eq:HSblock}. The second one is an immediate consequence of the definition of $G_l$.

		To prove the last assertion, consider the square matrix composed of the first $K+1$ rows of $A_l$, that is, of the elements $-a_{l,k}\,p_{l,k}(n)/(n+l)$ with $n = 1,\ldots,K+1$ and $k=0,\ldots,K$. This matrix is lower triangular because $p_{l,k}(n)=0$ for $n\leq k$. Its diagonal element in column $k$, corresponding to $n=k+1$, is
		\begin{equation*}
			-\frac{a_{l,k}}{l+k+1} \prod_{s=1}^k\frac{k+1-s}{l+k+1+s}\ne0.
		\end{equation*}
		Hence, $A_lc=0$ only if $c=0$, that is, $A_l$ is injective. In consequence, $c^*G_lc = \|A_lc\|_{\ell^2(\N)}^2 > 0$ for all $c \in \C^{K+1} \setminus\{0\}$, which completes the proof.
	\end{proof}

	\subsection{The limiting Gram matrix}\label{sec:gram-limit}
	The positive definiteness of each individual $G_l$ is not sufficient for Lipschitz stability on $\mathcal W_K$ since $l=|j|$ takes arbitrarily large values in~\eqref{eq:HSblock}. We thus next investigate the behavior of $G_l$ as $l\to\infty$.

	The Hilbert matrix $H_K$ in~\eqref{eq:Hilbert} is positive definite since it is the Gram matrix of the monomials:
	\begin{equation}\label{eq:poly}
		c^*H_Kc = \int_0^1 \Bigl| \sum_{k=0}^K c_ks^k \Bigr|^2 \,\di s > 0 \qquad \text{for all } c \in \C^{K+1} \setminus\{0\}.
	\end{equation}
	\begin{lemma}\label{lem:limit}
		Let $K\in\N_0$. Then
		\begin{equation}\label{eq:limit}
			G_l \to \pi^{-1} H_K \qquad \text{as } l\to\infty.
		\end{equation}
		More precisely,
		\begin{equation}\label{eq:rate}
			\|G_l - \pi^{-1} H_K\| \leq \frac{b_K}{\pi l} \qquad\text{with}\qquad b_K = (K+1)(2K^2+4K+3),
		\end{equation}
		for all $l\in\N$, where $\norm{\,\cdot\,}$ denotes the operator norm.
	\end{lemma}
	\begin{proof}
		Let $l\in\N$ and $k, k'\in\{0,\ldots,K\}$ be arbitrary. Our aim is to estimate the distance between $[G_l]_{k,k'}$ and the corresponding element $1/(\pi(k+k'+1))$ of $\pi^{-1}H_K$. To this end, we replace the products of the rational functions~\eqref{eq:p} in~\eqref{eq:G} by powers of a single variable and interpret the resulting series as a Riemann sum for an integral that can be evaluated explicitly.

		To begin with, set 
		\begin{equation*}
			\tau_{l,n} = \frac{n}{n+l}, \qquad n\in\N.	
		\end{equation*}
		For $s\in\{1,\dots,K\}$, we have
		\begin{equation*}
			\Bigl|\frac{n-s}{n+l+s} - \frac{n}{n+l}\Bigr|
			=\frac{s(2n+l)}{(n+l+s)(n+l)} \leq \frac{2s}{l}.
		\end{equation*}
		As the two fractions on the left-hand side are at most one in absolute value, the elementary estimate $|\prod_{s=1}^kx_s-\prod_{s=1}^ky_s| \leq \sum_{s=1}^k|x_s-y_s|$, valid whenever $|x_s|, |y_s|\leq1$ for all $s$, gives
		\begin{equation*}
			\big| p_{l,k}(n) - \tau_{l,n}^k \big| \leq \sum_{s=1}^k \frac{2s}{l} = \frac{k(k+1)}l.
		\end{equation*}
		Since $0 \leq p_{l,k}(n)\leq1$ and $0 < \tau_{l,n} < 1$, an application of the triangle inequality further yields
		\begin{align}
			\big| p_{l,k}(n) \, p_{l,k'}(n) - \tau_{l,n}^{k+k'} \big| &\leq \big| p_{l,k'}(n) \big| \big| p_{l,k}(n) - \tau_{l,n}^{k} \big| +  \big| \tau_{l,n}^{k} \big| \big| p_{l,k'}(n) - \tau_{l,n}^{k'} \big| \notag\\[1mm]
			&\leq \frac{k(k+1) + k'(k'+1)}l. \label{eq:prod-error}
		\end{align}

		By~\eqref{eq:G},
		\begin{equation}\label{eq:GlSl}
			[G_l]_{k,k'} = \frac{a_{l,k}a_{l,k'}}l \, S_l \qquad\text{with}\qquad
			S_l = \frac{1}{l} \sum_{n=1}^\infty \frac{p_{l,k}(n) p_{l,k'}(n)}{(1+n/l)^2}.
		\end{equation}
		Because $t \mapsto (1+t)^{-2}$ is decreasing on the positive real axis, comparing a Riemann sum with the corresponding integral shows that
		\begin{equation}\label{eq:S_estimate}
			0 \leq S_l \leq \frac{1}{l} \sum_{n=1}^\infty \frac{1}{(1+n/l)^2} \leq \int_0^\infty \frac{1}{(1+t)^2}\,\di t = 1.
		\end{equation}
		Moreover,
		\begin{equation*}
			l\leq\pi a_{l,k}a_{l,k'} = \sqrt{(l+2k+1)(l+2k'+1)} \leq l+2K+1,
		\end{equation*}
		and so the prefactor $a_{l,k} a_{l,k'}/l$ differs from $\pi^{-1}$ by at most $(2K+1)/(\pi l)$. Due to \eqref{eq:GlSl} and \eqref{eq:S_estimate}, it thus holds that
		\begin{equation*}
			\Bigl| [G_l]_{k,k'} - \frac{S_l}{\pi} \Bigr| \leq \frac{2K+1}{\pi l}.
		\end{equation*}
		Due to~\eqref{eq:prod-error} and the bound for the Riemann sum in \eqref{eq:S_estimate}, applying the triangle inequality results in
		\begin{align}
			\Bigl| [G_l]_{k,k'} - \frac{1}{\pi l } \sum_{n=1}^\infty \frac{\tau_{l,n}^{k+k'}}{(1+n/l)^2} \Bigr| &\leq \frac{2K+1}{\pi l} + \Bigl|\frac{S_l}{\pi} - \frac{1}{\pi l} \sum_{n=1}^\infty \frac{\tau_{l,n}^{k+k'}}{(1+n/l)^2} \Bigr|   \notag\\[1mm]
			& \leq \frac{(2K + 1) + k(k+1)+k'(k'+1)}{\pi l}   \notag\\[1mm]
			& \leq \frac{2 K^2 + 4 K +1}{\pi l}. \label{eq:step-product}
		\end{align}
		The remaining series on the left-hand side of \eqref{eq:step-product} is a Riemann sum whose integral gives the corresponding entry of $\pi^{-1}H_K$, as demonstrated in the following.

		For $m \in \N_0$, let $g_m(t) = t^m/(1+t)^{m+2}$, $t\geq0$, with the convention $g_0(0)=1$, so that
		\begin{equation*}
			\frac{\tau_{l,n}^{m}}{(1+n/l)^2}=g_m(n/l),\qquad n\in\N.
		\end{equation*}
		We have
		\begin{equation}\label{eq:gm_integral}
			\int_0^\infty g_m(t)\,\di t=\int_0^1 s^m\,\di s=\frac1{m+1}
		\end{equation}
		by the substitution $s=t/(1+t)$. The total variation of $g_m$ over the positive real axis is at most two: $g_0$ decreases monotonically from one to zero, and, due to
		\begin{equation*}
			g_m'(t)=\frac{t^{m-1}(m-2t)}{(1+t)^{m+3}}
		\end{equation*}
		for $m\geq1$, the function $g_m$ monotonically increases from zero to its maximum at $t=m/2$ and subsequently monotonically decreases to zero, with $0\leq g_m\leq1$. 
		
		For an integrable function of bounded variation, the error of the right endpoint Riemann sum with the mesh size $1/l$ is bounded by the total variation divided by $l$. Indeed, the error on each mesh interval is at most the length of the interval multiplied by the variation of the function over that interval, i.e.,
		\begin{equation*}
			\Bigl|\frac1lg_m(n/l)-\int_{(n-1)/l}^{n/l}g_m(t)\,\di t\Bigr|
			\leq\int_{(n-1)/l}^{n/l}\big|g_m(n/l)-g_m(t)\big|\,\di t
			\leq\frac{V_{m,n}}{l},
		\end{equation*}
		where $V_{m,n}$ is the total variation of $g_m$ over $[(n-1)/l,n/l]$. Summing over $n\in\N$ gives
		\begin{equation}\label{eq:step-riemann}
			\Bigl|\frac1l\sum_{n=1}^\infty g_m(n/l)-\int_0^\infty g_m(t)\,\di t\Bigr|
			\leq\frac1l\sum_{n=1}^\infty V_{m,n}\leq\frac{2}{l}.
		\end{equation}

		Combining~\eqref{eq:step-product}, \eqref{eq:gm_integral} and~\eqref{eq:step-riemann}, with $m=k+k'$ in the last two, we obtain
		\begin{equation*}
			\Bigl|[G_l]_{k,k'}-\frac1{\pi(k+k'+1)}\Bigr|
			\leq\frac{2K^2+4K+3}{\pi l}.
		\end{equation*}
		As the operator norm of a $(K+1)\times(K+1)$ matrix is at most $K+1$ times the largest absolute value of its elements, this proves~\eqref{eq:rate} and thereby also~\eqref{eq:limit}.
	\end{proof}

	\section{Sharp Lipschitz stability} \label{sec:stability}

	Throughout this section, $K\in\N_0$ is fixed, and $h_K>0$ is the smallest eigenvalue of the Hilbert matrix in~\eqref{eq:Hilbert}. Proposition~\ref{prop:block} and Lemma~\ref{lem:limit} already imply $\inf_{l\in\N_0}\lambda_{\min}(G_l)>0$, and hence Lipschitz stability. Determining the optimal constant requires identifying this infimum. Due to Lemma~\ref{lem:limit}, this infimum is at most $h_K/\pi$, and we will now prove that the smallest eigenvalue of every $G_l$ lies strictly above this threshold. The argument resorts to positive kernels for bounding a weighted norm of an auxiliary polynomial from above by the norm of the data associated with a single angular frequency. A lower bound for the same weighted norm in terms of the Hilbert matrix then yields the required estimate.

	\subsection{Weighted polynomial norm estimates} \label{sec:polynomial-estimates}

	For $l\in\N_0$ and $s\in(0,1)$ we introduce the positive weight
	\begin{equation}\label{eq:mu}
		\mu_l(s) = \int_s^1 t^{l-1}\,\di t
		=
		\begin{cases}
			\displaystyle\frac{1-s^{l}}{l}, & l\geq1,\\[6pt]
			-\log s, & l=0.
		\end{cases}
	\end{equation}
	The next lemma bounds a weighted polynomial norm by the norm of a sequence defined using the coefficients $p_{l,k}$ from~\eqref{eq:p}. 

	\begin{lemma}[A discrete moment inequality]\label{lem:discrete-moments}
		Let $l\in\N_0$ and $b=(b_0,\ldots,b_K)\in\C^{K+1}$. Set
		\begin{equation}\label{eq:Py}
			P(s)=\sum_{k=0}^K b_ks^k
			\qquad\text{and}\qquad y_{n,l}=\frac1{n+l}\sum_{k=0}^K p_{l,k}(n)b_k,
			\qquad n\in\N.
		\end{equation}
		Then $(y_{n,l})_{n\in\N}\in\ell^2(\N)$ and
		\begin{equation}\label{eq:discrete-moment-bound}
			\int_0^1\abs{P(s)}^2\mu_l(s)\,\di s
			\leq\sum_{n=1}^{\infty}\frac{l+2n-1}{l+2n}\abs{y_{n,l}}^2
			\leq\sum_{n=1}^{\infty}\abs{y_{n,l}}^2.
		\end{equation}
		The second inequality is strict whenever $b\neq0$.
	\end{lemma}
	\begin{proof}
		Since $0\leq p_{l,k}(n)\leq1$, we have $\abs{y_{n,l}}\leq(n+l)^{-1}\sum_{k=0}^K\abs{b_k}$, and hence $(y_{n,l})_{n\in\N}\in\ell^2(\N)$.

		For $n\in\N$ and $0<s<1$, define
		\begin{equation}\label{eq:kernel}
			d_{n,l}=\frac{(l+2n-1)!}{(n-1)!\,(n+l-1)!}
			\qquad\text{and}\qquad S_{n,l}(s)=d_{n,l}\frac{(1-s)s^{n-1}}{(1+s)^{l+2n}}.
		\end{equation}
		To prepare for proving~\eqref{eq:discrete-moment-bound}, we demonstrate that these positive kernels satisfy the identities
		\begin{equation}\label{eq:kernel-sums}
			\sum_{n=1}^{\infty}\frac{S_{n,l}(s)p_{l,k}(n)}{n+l}=s^k,
			\qquad\sum_{n=1}^{\infty}\frac{S_{n,l}(s)}{l+2n-1}=\frac1{1+s},
		\end{equation}
		and
		\begin{equation}\label{eq:kernel-integral}
			\int_0^1\frac{S_{n,l}(s)}{1+s}\mu_l(s)\,\di s=\frac1{l+2n}.
		\end{equation}
		The two series follow from the generating identity in Lemma~\ref{lem:generating}. By the definitions of $p_{l,k}$ and $d_{n,l}$,
		\begin{equation*}
			\frac{d_{n,l}p_{l,k}(n)}{n+l}=\frac{(l+2n-1)!}{(n-k-1)!\,(n+l+k)!}=\binom{l+2n-1}{n-k-1} \qquad \text{for } n\geq k+1,
		\end{equation*}
		whereas the terms with $n\leq k$ vanish. Thus, the first series in~\eqref{eq:kernel-sums} is a consequence of \eqref{eq:generating} with $r=l+2k+1$ and $m = n-k-1$. Concerning the second series in \eqref{eq:kernel-sums}, observe that
		\begin{equation*}
			\frac{d_{n,l}}{l+2n-1} = \binom{l+2n-2}{n-1}
		\end{equation*}
		and choose $r=l$ and $m = n-1$ in \eqref{eq:generating}.

		To prove~\eqref{eq:kernel-integral} when $l\geq1$, write its left-hand side as $d_{n,l} J_{n,l}$, with
		\begin{equation} \label{eq:J}
			J_{n,l}=\int_0^1\frac{(1-s)(1-s^{l})s^{n-1}}{l\,(1+s)^{l+2n+1}}\,\di s.
		\end{equation}
		The integrand in \eqref{eq:J}, say, $f$, satisfies $f(1/s)/s^2=f(s)$ for $s>0$. Thus, by the substitution $s\mapsto1/s$,
		\begin{equation*}
			\int_0^1 f(s)\,\di s = \int_1^\infty f(s)\,\di s,
		\end{equation*}
		that is,
		\begin{equation} \label{eq:J2}
			J_{n,l} = \frac{1}{2}\int_0^\infty \frac{(1-s)(1-s^{l})s^{n-1}}{l\,(1+s)^{l+2n+1}}\,\di s.
		\end{equation}
		Expanding the numerator in \eqref{eq:J2} and applying the formula for the beta integral on $(0,\infty)$~\cite[Eqs.~\href{https://dlmf.nist.gov/5.12.E3}{(5.12.3)} and \href{https://dlmf.nist.gov/5.12.E1}{(5.12.1)}]{DLMF} gives
		\begin{equation*}
			J_{n,l}
			=\frac{(n-1)!\,(n+l)!-n!\,(n+l-1)!}{l\,(l+2n)!}
			=\frac{(n-1)!\,(n+l-1)!}{(l+2n)!}.
		\end{equation*}
		
		For $l=0$, the identity
		\begin{equation*}
			\frac{\di}{\di s}\,\frac{s^n}{(1+s)^{2n}}=\frac{n(1-s)s^{n-1}}{(1+s)^{2n+1}}
		\end{equation*}
		and integration by parts, with vanishing boundary terms, yield
		\begin{equation*}
			J_{n,0}
			=\int_0^1\frac{(1-s)s^{n-1}(-\log s)}{(1+s)^{2n+1}}\,\di s
			=\frac1{n}\int_0^1\frac{s^{n-1}}{(1+s)^{2n}}\,\di s.
		\end{equation*}
		The last integrand, say, $g$, also satisfies $g(1/s)/s^2=g(s)$ for $s>0$, so the integral is half the beta integral over $(0,\infty)$ with parameters $n,n$, that is,
		\begin{equation*}
			J_{n,0}
			=\frac1{2n}\,\frac{((n-1)!)^2}{(2n-1)!}.
		\end{equation*}
		Multiplication by $d_{n,l}$ proves~\eqref{eq:kernel-integral} in both the $l \geq 1$ and $l = 0$ cases.

		The first identity in~\eqref{eq:kernel-sums} gives the series representation $P(s)=\sum_{n=1}^{\infty}S_{n,l}(s)y_{n,l}$, which converges absolutely for every $s\in(0,1)$ since
		\begin{equation*}
			\sum_{n=1}^{\infty}S_{n,l}(s)\abs{y_{n,l}}
			\leq\sum_{k=0}^K\abs{b_k}\sum_{n=1}^{\infty}\frac{S_{n,l}(s)p_{l,k}(n)}{n+l}
			=\sum_{k=0}^K\abs{b_k}s^k.
		\end{equation*}
		The Cauchy--Schwarz inequality and the second identity in~\eqref{eq:kernel-sums} now imply
		\begin{equation*}
			\abs{P(s)}^2
			\leq\Bigl(\sum_{n=1}^{\infty}\frac{S_{n,l}(s)}{l+2n-1}\Bigr)
			\Bigl(\sum_{n=1}^{\infty}S_{n,l}(s)(l+2n-1)\abs{y_{n,l}}^2\Bigr)
			=\frac1{1+s}\sum_{n=1}^{\infty}S_{n,l}(s)(l+2n-1)\abs{y_{n,l}}^2.
		\end{equation*}
		Integration against $\mu_l(s)\,\di s$, Tonelli's theorem and~\eqref{eq:kernel-integral} prove~\eqref{eq:discrete-moment-bound}. 
		
		Since $p_{l,k}(n)=0$ for $n\leq k$ and $p_{l,k}(k+1)>0$, if $y_{n,l}=0$ for $n=1,\ldots,K+1$ then \eqref{eq:Py} would successively imply that $b_0=\cdots=b_K=0$. Thus, if $b \neq 0$, at least one of these $y_{n,l}$ is nonzero. Since $(l+2n-1)/(l+2n)<1$ for every $n$, the second inequality in~\eqref{eq:discrete-moment-bound} is then strict.
	\end{proof}

	The next lemma bounds the same weighted polynomial norm from below, with coefficient weights matching the normalization of $A_l$.

	\begin{lemma}\label{lem:polynomial}
		For every $l\in\N_0$ and $P(s)=\sum_{k=0}^K b_ks^k$,
		\begin{equation}\label{eq:polynomial-bound}
			\int_0^1\abs{P(s)}^2\mu_l(s)\,\di s
			\geq h_K\sum_{k=0}^K\frac{\abs{b_k}^2}{l+2k+1}.
		\end{equation}
	\end{lemma}
	\begin{proof}
		The Gram representation of $H_K$ from \eqref{eq:poly} gives
		\begin{equation*}
			\int_0^1\Bigl|\sum_{k=0}^K z_ku^k\Bigr|^2\,\di u
			=z^*H_Kz\geq h_K\abs{z}^2,
			\qquad z\in\C^{K+1}.
		\end{equation*}
		Changing the order of integration by virtue of Tonelli's theorem and the subsequent substitution $s=tu$ therefore yield
		\begin{align*}
			\int_0^1\abs{P(s)}^2\mu_l(s)\,\di s
			&=\int_0^1t^{l-1}\int_0^t\abs{P(s)}^2\,\di s\,\di t\\
			&=\int_0^1t^{l}\int_0^1\Bigl|\sum_{k=0}^K b_kt^ku^k\Bigr|^2\,\di u\,\di t\\
			&\geq h_K\sum_{k=0}^K\abs{b_k}^2\int_0^1t^{l+2k}\,\di t
			=h_K\sum_{k=0}^K\frac{\abs{b_k}^2}{l+2k+1}. \qedhere
		\end{align*}
	\end{proof}

	\subsection{The exact constant and nonattainment} \label{sec:sharp}

	Combining Lemmas~\ref{lem:discrete-moments} and~\ref{lem:polynomial} leads to the following lower bound for the Gram matrices $G_l$ in~\eqref{eq:G}, which is the central estimate of this work.

	\begin{proposition}[Sharp Hilbert matrix inequality]\label{prop:sharp-block}
		For every $l\in\N_0$ and $c\in\C^{K+1}$,
		\begin{equation}\label{eq:defect}
			\pi c^*G_lc\geq h_K\abs{c}^2+\pi\sum_{n=1}^{\infty}\frac{\abs{(A_lc)_n}^2}{l+2n}.
		\end{equation}
		The last term on the right-hand side of~\eqref{eq:defect} is strictly positive for $c\neq0$, and thus
		\begin{equation}\label{eq:block-strict}
			\pi c^*G_lc>h_K\abs{c}^2,\qquad c\neq0.
		\end{equation}
		In particular,
		\begin{equation}\label{eq:block-inf}
			\lambda_{\min}(G_l)>\frac{h_K}{\pi}
			\qquad\text{for every $l\in\N_0$, and with}
			\qquad\inf_{l\in\N_0}\lambda_{\min}(G_l)=\frac{h_K}{\pi}.
		\end{equation}
		Moreover, $h_K$ cannot be replaced in~\eqref{eq:defect} by any larger constant that is independent of $l$.
	\end{proposition}
	\begin{proof}
		Let $l\in\N_0$ and $c\in\C^{K+1}$ be arbitrary, and choose $b_k=\sqrt{l+2k+1}\,c_k=\sqrt{\pi}\,a_{l,k}c_k$, $k\in\{0,\dots,K\}$, in Lemmas~\ref{lem:discrete-moments} and~\ref{lem:polynomial}. Due to~\eqref{eq:A} and~\eqref{eq:G}, the sequence defined in~\eqref{eq:Py} then satisfies
		\begin{equation}\label{eq:normalization}
			y_{n,l}=-\sqrt{\pi}\,(A_lc)_n
			\qquad\text{and}\qquad \sum_{n=1}^{\infty}\abs{y_{n,l}}^2=\pi c^*G_lc.
		\end{equation}
		Since $\abs{b_k}^2/(l+2k+1)=\abs{c_k}^2$, combining~\eqref{eq:polynomial-bound} with the first inequality in~\eqref{eq:discrete-moment-bound} gives
		\begin{equation*}
			h_K\abs{c}^2
			\leq\int_0^1\abs{P(s)}^2\mu_l(s)\,\di s
			\leq\sum_{n=1}^{\infty}\frac{l+2n-1}{l+2n}\abs{y_{n,l}}^2
			=\sum_{n=1}^{\infty}\abs{y_{n,l}}^2-\sum_{n=1}^{\infty}\frac{\abs{y_{n,l}}^2}{l+2n},
		\end{equation*}
		which is~\eqref{eq:defect} in light of~\eqref{eq:normalization}. Since $G_l=A_l^*A_l$ is positive definite by Proposition~\ref{prop:block}, we have $A_lc\neq0$ for $c\neq0$, and thus the last term on the right-hand side of~\eqref{eq:defect} is strictly positive for such $c$. This proves~\eqref{eq:block-strict} and, by minimizing over the unit sphere of $\C^{K+1}$, also the inequality in~\eqref{eq:block-inf}.

		According to Lemma~\ref{lem:limit}, $\pi G_l\to H_K$ in the operator norm, and thus $\lambda_{\min}(G_l)\to h_K/\pi$ as $l\to\infty$. Combined with the inequality in~\eqref{eq:block-inf}, this proves the equality in~\eqref{eq:block-inf}. To complete the proof, let $v$ be a unit eigenvector of $H_K$ corresponding to $h_K$. Then $\pi v^*G_lv\to h_K$ as $l\to\infty$, whereas
		\begin{equation*}
			0\leq\pi\sum_{n=1}^{\infty}\frac{\abs{(A_lv)_n}^2}{l+2n}
			\leq\frac{\pi v^*G_lv}{l+2}\to0 \qquad \text{as } l\to\infty
		\end{equation*}
		because $l+2n\geq l+2$ for all $n\in\N$. In other words, the difference between the left-hand side of~\eqref{eq:defect} and the last term on its right-hand side tends to $h_K$ for $c=v$, which precludes replacing $h_K$ by any larger constant that is independent of $l$.
	\end{proof}

	We are now ready to prove the main result of this work.

	\begin{proof}[Proof of Theorem~\ref{thm:stability}]
		Let $\eta\in\mathcal{W}_K$ be arbitrary and denote $c_j=c_j(\eta)$ for $j\in\Z$. By virtue of~\eqref{eq:HSblock}, Proposition~\ref{prop:sharp-block} and Parseval's identity~\eqref{eq:parseval},
		\begin{equation*}
			\norm{F\eta}_{\mathscr{L}_{\textup{HS}}(L^2_\diamond(\partial D))}^2
			=2\sum_{j\in\Z}c_j^*G_{\abs{j}}c_j
			\geq\frac{2h_K}{\pi}\sum_{j\in\Z}\abs{c_j}^2
			=\frac{2h_K}{\pi}\norm{\eta}_{L^2(D)}^2,
		\end{equation*}
		which is~\eqref{eq:stability} with the constant~\eqref{eq:optimal}. If $\eta\neq0$, then $c_j\neq0$ for at least one $j\in\Z$, and the corresponding term in the above sum obeys the strict inequality~\eqref{eq:block-strict}. In consequence, equality in~\eqref{eq:stability} only holds for $\eta=0$.

		To prove that the constant~\eqref{eq:optimal} is optimal, choose a real unit eigenvector $v\in\R^{K+1}$ of $H_K$ corresponding to $h_K$, and set
		\begin{equation}\label{eq:extremizing}
			\eta_j=\sum_{k=0}^K v_k\psi_{j,k},
			\qquad j\in\N.
		\end{equation}
		Then $\norm{\eta_j}_{L^2(D)}=1$ and, by~\eqref{eq:HSblock} and~\eqref{eq:limit},
		\begin{equation*}
			\norm{F\eta_j}_{\mathscr{L}_{\textup{HS}}(L^2_\diamond(\partial D))}^2
			=2v^*G_jv\to\frac{2h_K}{\pi}
			\qquad\text{as }j\to\infty.
		\end{equation*}
		Hence,~\eqref{eq:stability} cannot hold for any constant smaller than~\eqref{eq:optimal}. Finally, since $\overline{\psi_{j,k}}=\psi_{-j,k}$ and $v$ is real, the functions
		\begin{equation*}
			\eta_j^{\mathrm{re}}=\frac1{\sqrt2}\sum_{k=0}^K v_k(\psi_{j,k}+\psi_{-j,k}),
			\qquad j\in\N,
		\end{equation*}
		are real-valued. As their Zernike coefficient vectors for the angular indices $j$ and $-j$ both equal $v/\sqrt2$, it follows from~\eqref{eq:parseval} and~\eqref{eq:HSblock} that $\eta_j^{\mathrm{re}}$ has the same norm in $L^2(D)$ and the same data norm as $\eta_j$. In consequence, the constant~\eqref{eq:optimal} is optimal also for real-valued perturbations, which completes the proof.
	\end{proof}
	
	The preceding proof shows that the optimal ratio is approached by the perturbations in~\eqref{eq:extremizing} as $j\to\infty$, but no nonzero element of $\mathcal{W}_K$ realizes it. By virtue of~\eqref{eq:parseval} and~\eqref{eq:HSblock}, the optimal stability constant for the full Hilbert--Schmidt data norm when restricting the angular indices to a finite set $J\subset\Z$ is
	\begin{equation*}
		\Bigl(2\min_{j\in J}\lambda_{\min}(G_{\abs{j}})\Bigr)^{-1/2}<C_K^{\mathrm{opt}},
	\end{equation*}
	where the strict inequality follows from Proposition~\ref{prop:sharp-block} and that $J$ is finite. As the allowed angular indices exhaust $\Z$ through nested finite sets, these constants are nondecreasing and converge to $C_K^{\mathrm{opt}}$, again by Proposition~\ref{prop:sharp-block}.

	\subsection{An operator norm counterexample}\label{sec:operator-norm}

	We next demonstrate that the Hilbert--Schmidt norm in~\eqref{eq:stability} cannot be replaced by the operator norm of $\mathscr{L}(L^2_\diamond(\partial D))$, not even for harmonic perturbations, that is, for $K=0$.

	\begin{proposition}[Failure of operator norm Lipschitz stability]\label{prop:operator-norm}
		There is no constant $C>0$ such that
		\begin{equation*}
			\norm{\eta}_{L^2(D)}\leq C\norm{F\eta}_{\mathscr{L}(L^2_\diamond(\partial D))}
		\end{equation*}
		for every real-valued harmonic polynomial $\eta$ on $D$.
	\end{proposition}
	\begin{proof}
		Let us first consider the complex-valued harmonic polynomials $\eta_j=\psi_{j,0}$, $j\in\N$, which satisfy $\norm{\eta_j}_{L^2(D)}=1$. According to~\eqref{eq:element-formula} and the fact that the other matrix elements of $F\eta_j$ vanish,
		\begin{equation*}
			(F\eta_j)f_q=-\frac{a_{j,0}}{q+j}f_{q+j} \qquad\text{and}\qquad (F\eta_j)f_{-q-j}=-\frac{a_{j,0}}{q+j}f_{-q}, \qquad q\in\N,
		\end{equation*}
		and $(F\eta_j)f_m=0$ for $-j\leq m\leq-1$. Since $F\eta_j$ thus maps the Fourier basis of $L^2_\diamond(\partial D)$ to mutually orthogonal functions, its operator norm is the largest of the above coefficients in absolute value, that is,
		\begin{equation*}
			\norm{F\eta_j}_{\mathscr{L}(L^2_\diamond(\partial D))}=\frac{a_{j,0}}{j+1}=\frac{1}{\sqrt{\pi(j+1)}}\to0
			\qquad\text{as }j\to\infty.
		\end{equation*}
		Hence, the asserted estimate cannot hold for all complex-valued harmonic polynomials.

		To complete the proof, consider the real-valued harmonic polynomials $\eta_j^{\mathrm{re}}=(\psi_{j,0}+\psi_{-j,0})/\sqrt{2}$, $j\in\N$, which also satisfy $\norm{\eta_j^{\mathrm{re}}}_{L^2(D)}=1$. As the above formulas hold for $\psi_{-j,0}$ if the signs of all indices of the Fourier basis functions are reversed, the operator norms of $F\psi_{j,0}$ and $F\psi_{-j,0}$ coincide. The triangle inequality thus gives
		\begin{equation*}
			\norm{F\eta_j^{\mathrm{re}}}_{\mathscr{L}(L^2_\diamond(\partial D))}\leq\sqrt{\frac{2}{\pi(j+1)}}\to0
			\qquad\text{as }j\to\infty,
		\end{equation*}
		which proves the assertion.
	\end{proof}

	Observe that the linearized data of the functions employed in the above proof do not vanish in the Hilbert--Schmidt norm as $j\to\infty$, which is in line with Theorem~\ref{thm:stability}. Indeed, the squared Hilbert--Schmidt norm of $F\eta_j$ is the sum of the squares of the coefficients in the above formulas, and $F\eta_j^{\mathrm{re}}$ has the same Hilbert--Schmidt norm due to~\eqref{eq:HSblock}. In consequence,
	\begin{equation*}
		\norm{F\eta_j^{\mathrm{re}}}_{\mathscr{L}_{\textup{HS}}(L^2_\diamond(\partial D))}^2
		=\norm{F\eta_j}_{\mathscr{L}_{\textup{HS}}(L^2_\diamond(\partial D))}^2
		=\frac{2(j+1)}{\pi}\sum_{n=j+1}^{\infty}\frac{1}{n^2}\to\frac{2}{\pi}
		\qquad\text{as }j\to\infty,
	\end{equation*}
	where the limit follows by the integral test for infinite series.

	\subsection{The restricted normal operator}\label{sec:essential}

	Let $F_K$ be the restriction of $F$ to $\mathcal{W}_K$, and let 
	\begin{equation*}
		N_K=F_K^*F_K
	\end{equation*}
	be the associated normal operator on $\mathcal{W}_K$, with the adjoint defined with respect to the inner products of $L^2(D)$ and $\mathscr{L}_{\textup{HS}}(L^2_\diamond(\partial D))$. According to Theorem~\ref{thm:stability}, $F_K$ is an isomorphism onto its closed range and $N_K$ is boundedly invertible. In this subsection, we demonstrate that the angular decomposition of Proposition~\ref{prop:block} leads to a more precise description for the spectrum of~$N_K$.

	To this end, define the coefficient map
	\begin{equation*}
		\mathcal{U}_K\colon \mathcal{W}_K\to\ell^2(\Z;\C^{K+1}),\qquad(\mathcal{U}_K\eta)_j=c_j(\eta),
	\end{equation*}
	which is unitary due to~\eqref{eq:parseval}. Moreover, let $I_{\ell^2(\Z)}\otimes H_K$ denote the block diagonal operator on $\ell^2(\Z;\C^{K+1})$ with the same block $H_K$ at every angular index, and recall that the essential spectrum of a bounded self-adjoint operator is obtained by removing the isolated eigenvalues of finite multiplicity from its spectrum.

	\begin{theorem}\label{thm:essential}
		For every $K\in\N_0$, one has
		\begin{equation}\label{eq:normal}
			\mathcal{U}_KN_K\mathcal{U}_K^*=\frac2\pi I_{\ell^2(\Z)}\otimes H_K+\mathcal{C}_K,
		\end{equation}
		where $\mathcal{C}_K$ is a self-adjoint Hilbert--Schmidt operator on $\ell^2(\Z;\C^{K+1})$. Consequently,
		\begin{equation}\label{eq:essential}
			\sigma_{\mathrm{ess}}(N_K)=\frac2\pi\sigma(H_K).
		\end{equation}
	\end{theorem}
	\begin{proof}
		By the definition of $N_K$ and~\eqref{eq:HSblock},
		\begin{equation*}
			\inner{N_K\eta,\eta}_{L^2(D)}=\norm{F\eta}_{\mathscr{L}_{\textup{HS}}(L^2_\diamond(\partial D))}^2=\sum_{j\in\Z}c_j(\eta)^*(2G_{\abs{j}})c_j(\eta)
		\end{equation*}
		for all $\eta\in\mathcal{W}_K$. Since a bounded self-adjoint operator is uniquely determined by its quadratic form, this means that
		\begin{equation}\label{eq:normal-blocks}
			\mathcal{U}_KN_K\mathcal{U}_K^*=\bigoplus_{j\in\Z}2G_{\abs{j}},
		\end{equation}
		that is, $N_K$ is unitarily equivalent to a block diagonal operator. In consequence,~\eqref{eq:normal} holds if $\mathcal{C}_K$ is chosen to be the block diagonal operator whose blocks are the self-adjoint matrices $2G_{\abs{j}}-2\pi^{-1}H_K$ for $j\in\Z$. Since the Hilbert--Schmidt norm of a matrix in $\C^{(K+1)\times(K+1)}$ is at most $\sqrt{K+1}$ times its operator norm, the estimate~\eqref{eq:rate} gives
		\begin{align*}
			\norm{\mathcal{C}_K}_{\mathscr{L}_{\textup{HS}}(\ell^2(\Z;\C^{K+1}))}^2
			&=\sum_{j\in\Z}\norm{2G_{\abs{j}}-2\pi^{-1}H_K}_{\mathscr{L}_{\textup{HS}}(\C^{K+1})}^2\\
			&\leq\norm{2G_0-2\pi^{-1}H_K}_{\mathscr{L}_{\textup{HS}}(\C^{K+1})}^2+\frac{8(K+1)b_K^2}{\pi^2}\sum_{l=1}^{\infty}\frac1{l^2}<\infty.
		\end{align*}
		In particular, $\mathcal{C}_K$ is a Hilbert--Schmidt operator and thus compact. The spectrum of the block diagonal operator $2\pi^{-1}I_{\ell^2(\Z)}\otimes H_K$ consists of the eigenvalues of $2\pi^{-1}H_K$, each of which has infinite multiplicity, and it thus coincides with the essential spectrum of this operator. Hence,~\eqref{eq:essential} follows from~\eqref{eq:normal} and Weyl's theorem on the invariance of the essential spectrum under compact self-adjoint perturbations~\cite[Theorem~XIII.14]{ReedSimonIV}.
	\end{proof}

	The block representation~\eqref{eq:normal-blocks} also characterizes the whole spectrum of $N_K$. To be more precise,
	\begin{equation}\label{eq:full-spectrum}
		\sigma(N_K)=\overline{\bigcup_{l\in\N_0}\sigma(2G_l)}\qquad\text{and}\qquad\min\sigma(N_K)=\frac{2h_K}{\pi}=(C_K^{\mathrm{opt}})^{-2}.
	\end{equation}
	Indeed, every eigenvalue of a block $2G_l$ belongs to the spectrum of the direct sum in~\eqref{eq:normal-blocks}, whereas the resolvents of the blocks are uniformly bounded at any point outside the closure of their spectra. The value of the minimum then follows from~\eqref{eq:block-inf}. Take note that this minimum belongs to the essential spectrum of $N_K$ by~\eqref{eq:essential}, but it is not an eigenvalue of $N_K$ due to the strict inequality~\eqref{eq:block-strict}.

	\begin{remark}\label{rem:spectrum}
		Theorem~\ref{thm:essential} and its proof reveal that, at high angular frequencies, the data retain information about all $K+1$ radial coefficients through the positive definite quadratic form
		\begin{equation*}
			\frac2\pi c^*H_Kc=\frac2\pi\int_0^1\Bigl|\sum_{k=0}^Kc_ks^k\Bigr|^2\,\di s, \qquad c\in\C^{K+1}.
		\end{equation*}
		For $K\geq1$, this information is not determined by the boundary trace of the perturbation, not even for polynomial perturbations. For example, since $R^l_{l+2k}(1)=1$ by~\eqref{eq:jacobi} and the stated Jacobi normalization, the polynomials
		\begin{equation*}
			\eta_j=\psi_{j,0}-\frac{a_{j,0}}{a_{j,1}}\psi_{j,1},\qquad j\in\N,
		\end{equation*}
		vanish on $\partial D$, but~\eqref{eq:parseval}, \eqref{eq:HSblock} and~\eqref{eq:limit} give
		\begin{equation*}
			\norm{\eta_j}_{L^2(D)}^2\to2 \qquad\text{and}\qquad \norm{F\eta_j}_{\mathscr{L}_{\textup{HS}}(L^2_\diamond(\partial D))}^2\to\frac{2}{3\pi}
		\end{equation*}
        as $j\to\infty$.
	\end{remark}

	\subsection{Dependence on the radial cutoff} \label{sec:asymptotic}

	This subsection considers the dependence of the optimal constant~\eqref{eq:optimal} on the radial cutoff $K$. The constant can be evaluated with the help of the smallest eigenvalue of $H_K$ or, equivalently, the largest eigenvalue of the explicitly known inverse of $H_K$~\cite{Choi}. In particular, since $h_0=1$ and $h_1=(4-\sqrt{13})/6$, the first two values are
	\begin{equation}\label{eq:small-K}
		C_0^{\mathrm{opt}}=\sqrt{\frac\pi2}
		\qquad\text{and}\qquad C_1^{\mathrm{opt}}=\sqrt{\pi(4+\sqrt{13})}.
	\end{equation}
	Observe that the optimal constant for harmonic perturbations is smaller by the factor $\sqrt2$ than the constant in Theorem~\ref{thm:GH} for $K=0$. The following proposition describes the behavior of the optimal constant for large $K$.

	\begin{proposition}[Asymptotics of stability constant]\label{prop:asymptotic}
		As $K\to\infty$,
		\begin{equation}\label{eq:asymptotic}
			C_K^{\mathrm{opt}}
			=\frac{(3+2\sqrt2)^{K+1}}{2^{19/8}(\pi K)^{1/4}}\bigl(1+o(1)\bigr).
		\end{equation}
		Consequently, $\lim_{K\to\infty}(C_K^{\mathrm{opt}})^{1/K}=3+2\sqrt2$.
	\end{proposition}
	\begin{proof}
		According to a classical result of Szeg\H{o}~\cite{Sze}, here given in the normalization that is also used in~\cite[Remark~2.2]{ZCEW}, the smallest eigenvalue of the Hilbert matrix satisfies
		\begin{equation}\label{eq:h-asymptotic}
			h_K=2^{15/4}\pi^{3/2}K^{1/2}(\sqrt2-1)^{4K+4}\bigl(1+o(1)\bigr)
			\qquad\text{as }K\to\infty.
		\end{equation}
		Substituting~\eqref{eq:h-asymptotic} into~\eqref{eq:optimal} and noting that $(\sqrt2-1)^{-2}=3+2\sqrt2$ proves~\eqref{eq:asymptotic}, which in turn implies the asserted limit.
	\end{proof}

	Table~\ref{tab:constants} lists numerical values for the optimal constant~\eqref{eq:optimal} and the leading term in~\eqref{eq:asymptotic} for $K\leq5$. The asymptotic approximation is rather accurate already for small values of $K$.
	\begin{table}[htb]
		\centering
		\caption{The optimal stability constant and the leading term in~\eqref{eq:asymptotic}, rounded to three decimal places.}
		\label{tab:constants}
		\begin{tabular}{c|rrrrrr}
			$K$ & $0$ & $1$ & $2$ & $3$ & $4$ & $5$ \\
			\hline
			$C_K^{\mathrm{opt}}$ & $1.253$ & $4.888$ & $24.177$ & $127.450$ & $691.192$ & $3808.780$ \\
			Asymptotic & --- & $4.919$ & $24.108$ & $126.967$ & $688.665$ & $3796.051$
		\end{tabular}
	\end{table}

	Finally, let us compare the optimal constant on $\mathcal{W}_K$ with the constant $\sqrt{2\pi}\binom{2K}{K}$ of Theorem~\ref{thm:GH} on $\mathcal{A}_K$ for $K\geq1$. Their ratio and its asymptotic behavior are
	\begin{equation}\label{eq:comparison-GH}
		\frac{C_K^{\mathrm{opt}}}{\sqrt{2\pi}\binom{2K}{K}}
			=\frac{1}{2\binom{2K}{K}\sqrt{h_K}}
			\sim\frac{3+2\sqrt2}{2^{23/8}\pi^{1/4}}K^{1/4}\Bigl(\frac{3+2\sqrt2}{4}\Bigr)^K
			\qquad\text{as }K\to\infty,
	\end{equation}
	where the asymptotics follow from~\eqref{eq:asymptotic} and Stirling's formula~\cite[Eq.~\href{https://dlmf.nist.gov/5.11.E7}{(5.11.7)}]{DLMF}. Since $(3+2\sqrt2)/4>1$, the optimal constant on $\mathcal{W}_K$ thus grows exponentially faster than the stability constant of Theorem~\ref{thm:GH} for the subset $\mathcal{A}_K$ defined by the sign condition.

	\section{Finitely many Fourier current patterns}\label{sec:finite}

	This section proves Theorem~\ref{thm:finite}, which considers the setting where both the applied currents and the measured voltages are restricted to finitely many Fourier modes. For $K,L\in\N_0$, let
	\begin{equation}\label{eq:finite-space}
		\mathcal{W}_{K,L}=\mspan\{\,\psi_{j,k}\mid \abs{j}\leq L,\ 0\leq k\leq K\,\}\subset\mathcal{W}_K,
	\end{equation}
	and let $Q_M$ be the orthogonal projection in $L^2_\diamond(\partial D)$ onto $\mspan\{\,f_m\mid1\leq\abs{m}\leq M\,\}$, where $M\in\N$. In other words, $Q_M(F\eta)Q_M$ represents the data from $2M$ Fourier current patterns with the voltages projected onto the same $2M$ modes; cf.~\cite[section~4]{AGHH}.

	We prove that the constant in~\eqref{eq:finite-stability} can be chosen to be
	\begin{equation}\label{eq:finite-B}
		B_K=9\sqrt{\frac\pi2}\frac{(K+1)^{K+1}}{K!}48^K,\qquad K\in\N_0.
	\end{equation}
	Note that this explicit constant is independent of the angular cutoff $L$, but it is not claimed to be optimal. According to Stirling's formula~\cite[Eq.~\href{https://dlmf.nist.gov/5.11.E7}{(5.11.7)}]{DLMF},
	\begin{equation*}
		B_K\sim\frac{9\e}{2}\sqrt K\,(48\e)^K\qquad\text{as }K\to\infty,
	\end{equation*}
	that is, $B_K$ grows exponentially in $K$, but at a higher rate than the optimal constant for the full data; cf.~\eqref{eq:asymptotic}.

	The proof of Theorem~\ref{thm:finite} is based on the following estimate that only employs the first $l+K+1$ rows of $A_l$.

	\begin{lemma}\label{lem:finite-block}
		For all $K,l\in\N_0$ and $c\in\C^{K+1}$,
		\begin{equation}\label{eq:finite-block}
			\abs{c}^2\leq2B_K^2\sum_{n=1}^{l+K+1}\abs{(A_lc)_n}^2.
		\end{equation}
	\end{lemma}

	The proof of Lemma~\ref{lem:finite-block} is given in Appendix~\ref{app:finite}. It is based on the orthogonality of the Jacobi polynomials and the first $K+1$ rows of $A_l$ when $l\leq K$, and on polynomial interpolation combined with divided differences when $l\geq K$.

	\begin{proof}[Proof of Theorem~\ref{thm:finite}]
		Let $\eta\in\mathcal{W}_{K,L}$ be arbitrary. As in Proposition~\ref{prop:block}, the angular decomposition of the data gives
		\begin{equation}\label{eq:finite-HSblock}
			\norm{Q_M(F\eta)Q_M}_{\mathscr{L}_{\textup{HS}}(L^2_\diamond(\partial D))}^2=2\sum_{\abs{j}\leq L}\sum_{n=1}^{M-\abs{j}}\abs{(A_{\abs{j}}c_j(\eta))_n}^2.
		\end{equation}
		Indeed, the element $(A_{\abs{j}}c_j(\eta))_n$ corresponds to two matrix elements of $F\eta$, one with positive and the other with negative Fourier indices, and in both cases the absolute values of the two indices are $n$ and $n+\abs{j}$. Hence, these matrix elements are included in the truncated data precisely when $n+\abs{j}\leq M$. Since the condition~\eqref{eq:finite-cutoff} guarantees that $M-\abs{j}\geq\abs{j}+K+1$ for all $\abs{j}\leq L$, it follows from~\eqref{eq:parseval}, Lemma~\ref{lem:finite-block} and~\eqref{eq:finite-HSblock} that
		\begin{equation*}
			\norm{\eta}_{L^2(D)}^2=\sum_{\abs{j}\leq L}\abs{c_j(\eta)}^2
			\leq2B_K^2\sum_{\abs{j}\leq L}\sum_{n=1}^{\abs{j}+K+1}\abs{(A_{\abs{j}}c_j(\eta))_n}^2
			\leq B_K^2\norm{Q_M(F\eta)Q_M}_{\mathscr{L}_{\textup{HS}}(L^2_\diamond(\partial D))}^2,
		\end{equation*}
		which completes the proof.
	\end{proof}

	For harmonic perturbations, i.e., for $K=0$, the constant $B_0$ in~\eqref{eq:finite-stability} can be replaced by $\sqrt\pi$. In this case $c=c_0\in\C$ and the first $l+1$ rows of $A_l$ satisfy
	\begin{equation*}
		\sum_{n=1}^{l+1}\abs{(A_lc)_n}^2=\frac{l+1}{\pi}\abs{c_0}^2\sum_{n=1}^{l+1}\frac1{(n+l)^2}\geq\frac{\abs{c_0}^2}{2\pi},
	\end{equation*}
	since the last sum is bounded from below by $\int_{l+1}^{2l+2}t^{-2}\,\di t=1/(2(l+1))$. The claim thus follows by the same line of reasoning as in the proof of Theorem~\ref{thm:finite}.

	Let us make a few remarks on Theorem~\ref{thm:finite}. For a fixed $K$, the number of Fourier current patterns required for Lipschitz stability with a constant independent of $L$ only grows linearly in $L$. The truncated data correspond to a matrix with $(2M)^2$ elements if its vanishing elements and symmetries are not taken into account. Moreover, the estimate~\eqref{eq:finite-stability} concerns finitely many Fourier current patterns for the continuum model; the approximation of such data by electrode measurements is considered, e.g., in~\cite{GH2021,Hanke2011,Hyvonen2009}.

	The weaker condition $M\geq L+K+1$ already guarantees that the map $\eta\mapsto Q_M(F\eta)Q_M$ is injective on $\mathcal{W}_{K,L}$ because the first $K+1$ rows of each $A_l$ form a triangular matrix with nonzero diagonal. However, a fixed excess $M-L$ does not allow a stability constant that is independent of $L$: for $M\geq L+1$, it follows from~\eqref{eq:finite-HSblock} that
	\begin{equation*}
		\norm{Q_M(F\psi_{L,0})Q_M}_{\mathscr{L}_{\textup{HS}}(L^2_\diamond(\partial D))}^2=\frac{2(L+1)}{\pi}\sum_{n=1}^{M-L}\frac{1}{(n+L)^2}\leq\frac{2(M-L)}{\pi(L+1)},
	\end{equation*}
	whereas $\norm{\psi_{L,0}}_{L^2(D)}=1$. In particular, Lipschitz stability with a constant independent of $L$ is impossible if $M-L=o(L)$ as $L\to\infty$.

	\begin{remark}\label{rem:near-sharp}
		Increasing the number of current patterns yields a stability estimate for the truncated data with a constant that approaches the optimal full-data constant. To quantify this, let $G_l^{(N)}$ be the Gram matrix of the first $N$ rows of $A_l$. Since the operator norm of the positive semidefinite matrix $G_l-G_l^{(N)}$ is bounded by its trace, the bound $0\leq p_{l,k}\leq1$ gives
		\begin{equation}\label{eq:finite-tail}
			0\leq G_l-G_l^{(N)}\leq\frac{(K+1)(l+K+1)}{\pi(N+l)}I,\qquad l\in\N_0,\quad N\in\N,
		\end{equation}
		because $\sum_{k=0}^Ka_{l,k}^2=\pi^{-1}(K+1)(l+K+1)$ and $\sum_{n>N}(n+l)^{-2}\leq(N+l)^{-1}$. Set
		\begin{equation*}
			\rho_{K,L,M}=\frac{(K+1)(L+K+1)}{Mh_K}.
		\end{equation*}
		If $\rho_{K,L,M}<1$, then $M>L$ because $h_K\leq1$, and~\eqref{eq:finite-tail} with $N=M-l$, together with the lower bound $G_l\geq(h_K/\pi)I$ from~\eqref{eq:block-inf}, shows that
		\begin{equation*}
			G_l^{(M-l)}\geq\frac{h_K}{\pi}\bigl(1-\rho_{K,L,M}\bigr)I,\qquad 0\leq l\leq L.
		\end{equation*}
		Inserting this lower bound into~\eqref{eq:finite-HSblock} yields
		\begin{equation}\label{eq:near-sharp}
			\norm{\eta}_{L^2(D)}\leq\frac{C_K^{\mathrm{opt}}}{\sqrt{1-\rho_{K,L,M}}}\norm{Q_M(F\eta)Q_M}_{\mathscr{L}_{\textup{HS}}(L^2_\diamond(\partial D))},\qquad\eta\in\mathcal{W}_{K,L}.
		\end{equation}
		Observe that the factor multiplying $C_K^{\mathrm{opt}}$ in~\eqref{eq:near-sharp} tends to one as $M\to\infty$ for fixed $K$ and $L$.
	\end{remark}

	\section{General domains}\label{sec:generalizations}

 In this section, the main results are generalized to bounded simply connected $C^{1,\alpha}$ domains with the help of conformal mappings, following~\cite[section~2]{GH}; see also~\cite[section~6]{BHH}. The stability constants are affected by the conformal mapping if the standard $L^2$ norms are employed (subsections~\ref{sec:conformal} and~\ref{sec:transformed-currents}), whereas the optimal constant and the spectral description carry over as such to a conformally weighted formulation (subsection~\ref{sec:weighted}).

	\subsection{Conformal pullback and norm comparisons}\label{sec:conformal}

	Let $\Omega\subset\R^2$ be a bounded simply connected $C^{1,\alpha}$ domain, $0<\alpha<1$, and let $\Psi\colon \Omega\to D$ be a Riemann map with inverse $\Phi=\Psi^{-1}$. Due to the Kellogg--Warschawski theorem~\cite{Pommerenke1992,Warschawski1932}, both $\Psi$ and $\Phi$ have extensions to the closures of their respective domains with H\"older continuous and nonvanishing complex derivatives. In particular,
	\begin{equation}\label{eq:kappa}
		\kappa_\Psi=\norm{\Psi'}_{L^\infty(\partial\Omega)}\norm{\Phi'}_{L^\infty(\partial D)}=\frac{\max_{z\in\partial\Omega}\abs{\Psi'(z)}}{\min_{z\in\partial\Omega}\abs{\Psi'(z)}}\geq1
	\end{equation}
	is a finite constant, where the second equality follows from $\Phi'\circ\Psi=1/\Psi'$. Let $F_\Omega$ be the counterpart of $F$ for $\Omega$, that is, the operator defined by~\eqref{eq:Fgamma} at the unit conductivity with $D$ replaced by $\Omega$. According to~\cite[Theorem~2.1]{BHH},
	\begin{equation*}
		F_\Omega\in\mathscr{L}\bigl(L^2(\Omega),\mathscr{L}_{\textup{HS}}(L^2_\diamond(\partial\Omega))\bigr).
	\end{equation*}
	The perturbation spaces on $\Omega$ are defined via the conformal pullback:
	\begin{equation*}
		\widetilde{\mathcal{W}}_K=\{\,\eta\in L^2(\Omega)\mid\eta\circ\Phi\in\mathcal{W}_K\,\}
	\end{equation*}
	and 
	\begin{equation*}
		\widetilde{\mathcal{W}}_{K,L}=\{\,\eta\in L^2(\Omega)\mid\eta\circ\Phi\in\mathcal{W}_{K,L}\,\}.
	\end{equation*}
	Since the map $\eta\mapsto\eta\circ\Phi$ is an isomorphism from $L^2(\Omega)$ onto $L^2(D)$, the spaces $\widetilde{\mathcal{W}}_K$ are closed, infinite-dimensional and nested, and their union is dense in $L^2(\Omega)$. Observe that $\widetilde{\mathcal{W}}_0$ is the harmonic Bergman space on $\Omega$ because harmonicity is conformally invariant. For $K\geq1$, the spaces $\widetilde{\mathcal{W}}_K$ are defined by the chosen conformal pullback and need not coincide with the spaces of square-integrable polyharmonic functions on $\Omega$.

	A change of variables and the maximum modulus principle for the analytic functions $\Psi'$ and $\Phi'$ give
	\begin{equation}\label{eq:eta-equiv}
		\frac{\norm{\eta\circ\Phi}_{L^2(D)}}{\norm{\Psi'}_{L^\infty(\partial\Omega)}}\leq\norm{\eta}_{L^2(\Omega)}\leq\norm{\Phi'}_{L^\infty(\partial D)}\norm{\eta\circ\Phi}_{L^2(D)}
	\end{equation}
	for all $\eta\in L^2(\Omega)$. In order to compare the data norms, we introduce the current transformation
	\begin{equation}\label{eq:current-map}
		\mathcal{J}\colon L^2_\diamond(\partial D)\to L^2_\diamond(\partial\Omega),\qquad \mathcal{J}f=\abs{\Psi'}(f\circ\Psi).
	\end{equation}
	A change of variables on the boundary shows that $\mathcal{J}$ preserves the zero-mean condition. $\mathcal{J}$ is invertible with $\mathcal{J}^{-1}g=\abs{\Phi'}(g\circ\Phi)$ and satisfies
	\begin{equation*}
		\norm{\mathcal{J}}^2\leq\norm{\Psi'}_{L^\infty(\partial\Omega)} \qquad\text{and}\qquad \norm{\mathcal{J}^{-1}}^2\leq\norm{\Phi'}_{L^\infty(\partial D)}.
	\end{equation*}
	Moreover, if $u$ is the electric potential corresponding to the current density $\mathcal{J}f$ on $\partial\Omega$ and the unit conductivity in $\Omega$, then $u\circ\Phi$ has the Neumann trace $f$ on $\partial D$, and it thus differs from $u_f^1$ only by an additive constant. Hence, the conformal invariance of~\eqref{eq:Fgamma} yields
	\begin{equation}\label{eq:conformal-operator}
		F(\eta\circ\Phi)=\mathcal{J}^*(F_\Omega\eta)\mathcal{J},\qquad\eta\in L^2(\Omega),
	\end{equation}
	where $\mathcal{J}^*$ is the adjoint of $\mathcal{J}$ with respect to the inner products of $L^2(\partial D)$ and $L^2(\partial\Omega)$. To be more precise, the identity~\eqref{eq:conformal-operator} first follows for bounded perturbations and then extends to $L^2(\Omega)$ by density and the boundedness of $F$ and $F_\Omega$. Since the Hilbert--Schmidt norm of a product of a Hilbert--Schmidt operator and bounded operators is at most the product of the Hilbert--Schmidt norm of the former and the operator norms of the latter, applying this property to~\eqref{eq:conformal-operator} and to the inverse relation $F_\Omega\eta=(\mathcal{J}^{-1})^*F(\eta\circ\Phi)\mathcal{J}^{-1}$ gives
	\begin{equation}
			\frac{\norm{F(\eta\circ\Phi)}_{\mathscr{L}_{\textup{HS}}(L^2_\diamond(\partial D))}}{\norm{\Psi'}_{L^\infty(\partial\Omega)}}
			\leq\norm{F_\Omega\eta}_{\mathscr{L}_{\textup{HS}}(L^2_\diamond(\partial\Omega))} \leq\norm{\Phi'}_{L^\infty(\partial D)}\norm{F(\eta\circ\Phi)}_{\mathscr{L}_{\textup{HS}}(L^2_\diamond(\partial D))} \label{eq:HS-equiv}
	\end{equation}
	for all $\eta\in L^2(\Omega)$. We are now ready to generalize Theorem~\ref{thm:stability}.

	\begin{theorem}\label{thm:Omega}
		For every $K\in\N_0$,
		\begin{equation}\label{eq:stability-Omega}
			\norm{\eta}_{L^2(\Omega)}\leq\kappa_\Psi C_K^{\mathrm{opt}}\norm{F_\Omega\eta}_{\mathscr{L}_{\textup{HS}}(L^2_\diamond(\partial\Omega))},\qquad\eta\in\widetilde{\mathcal{W}}_K.
		\end{equation}
		Moreover, the optimal constant $C_{K,\Omega}^{\mathrm{opt}}$ for an estimate of the form~\eqref{eq:stability-Omega} on $\widetilde{\mathcal{W}}_K$ satisfies
		\begin{equation}\label{eq:Omega-constant}
			\kappa_\Psi^{-1}C_K^{\mathrm{opt}}\leq C_{K,\Omega}^{\mathrm{opt}}\leq\kappa_\Psi C_K^{\mathrm{opt}}.
		\end{equation}
	\end{theorem}
	\begin{proof}
		The estimate~\eqref{eq:stability-Omega} follows by combining the upper bound in~\eqref{eq:eta-equiv}, Theorem~\ref{thm:stability} and the lower bound in~\eqref{eq:HS-equiv}, which also proves the upper bound in~\eqref{eq:Omega-constant}. Conversely, the lower bound in~\eqref{eq:eta-equiv}, the definition of $C_{K,\Omega}^{\mathrm{opt}}$ and the upper bound in~\eqref{eq:HS-equiv} show that
		\begin{equation*}
			\norm{\eta\circ\Phi}_{L^2(D)}\leq\kappa_\Psi C_{K,\Omega}^{\mathrm{opt}}\norm{F(\eta\circ\Phi)}_{\mathscr{L}_{\textup{HS}}(L^2_\diamond(\partial D))}
		\end{equation*}
		for all $\eta\in\widetilde{\mathcal{W}}_K$. Since $\eta\mapsto\eta\circ\Phi$ maps $\widetilde{\mathcal{W}}_K$ onto $\mathcal{W}_K$, the optimality of $C_K^{\mathrm{opt}}$ in Theorem~\ref{thm:stability} gives $C_K^{\mathrm{opt}}\leq\kappa_\Psi C_{K,\Omega}^{\mathrm{opt}}$, which is the lower bound in~\eqref{eq:Omega-constant}.
	\end{proof}

	Take note that the factor $\kappa_\Psi$ in~\eqref{eq:Omega-constant} is independent of $K$. In particular, the optimal constant on $\Omega$ grows at the same exponential rate as that on the unit disk: Proposition~\ref{prop:asymptotic} and~\eqref{eq:Omega-constant} give
	\begin{equation*}
		\lim_{K\to\infty}(C_{K,\Omega}^{\mathrm{opt}})^{1/K}=3+2\sqrt2.
	\end{equation*}

	\subsection{Finitely many transformed currents}\label{sec:transformed-currents}

	In order to generalize Theorem~\ref{thm:finite}, the Fourier current patterns are replaced by their conformally transformed counterparts
	\begin{equation}\label{eq:fhat}
		\widehat f_m=\mathcal{J}f_m=\abs{\Psi'}(f_m\circ\Psi)\in L^2_\diamond(\partial\Omega),\qquad m\in\Z'.
	\end{equation}
	According to~\eqref{eq:conformal-operator}, the corresponding matrix elements of the data satisfy
	\begin{equation}\label{eq:elements-Omega}
		\inner{F(\eta\circ\Phi)f_m,f_n}=\inner{(F_\Omega\eta)\widehat f_m,\widehat f_n}_{L^2(\partial\Omega)},\qquad m,n\in\Z'.
	\end{equation}
	\begin{theorem}\label{thm:finite-Omega} 
		Let $K,L\in\N_0$ and suppose that $M\in\N$ satisfies $M\geq 2L+K+1$. Then, for every $\eta\in\widetilde{\mathcal{W}}_{K,L}$,
		\begin{equation}\label{eq:finite-Omega}
			\norm{\eta}_{L^2(\Omega)}\leq\norm{\Phi'}_{L^\infty(\partial D)}B_K\Bigl(\sum_{0<\abs{m},\abs{n}\leq M}\bigl|\inner{(F_\Omega\eta)\widehat f_m,\widehat f_n}_{L^2(\partial\Omega)}\bigr|^2\Bigr)^{1/2},
		\end{equation}
		where $B_K$ is defined in~\eqref{eq:finite-B}.
	\end{theorem}
	\begin{proof}
		By~\eqref{eq:elements-Omega}, the sum in~\eqref{eq:finite-Omega} is $\norm{Q_MF(\eta\circ\Phi)Q_M}_{\mathscr{L}_{\textup{HS}}(L^2_\diamond(\partial D))}^2$. The claim thus follows by applying Theorem~\ref{thm:finite} to $\eta\circ\Phi\in\mathcal{W}_{K,L}$ and using the upper bound in~\eqref{eq:eta-equiv}.
	\end{proof}

	\subsection{An exact weighted formulation}\label{sec:weighted}

	The optimal constant of Theorem~\ref{thm:stability} and the spectral description of subsection~\ref{sec:essential} depend on the employed inner products, and thus they do not, in general, carry over to $\Omega$ if the standard norms are used; cf.~\eqref{eq:Omega-constant}. However, they do carry over if the perturbation is measured in a suitably weighted norm and the data are represented with respect to the transformed current patterns~\eqref{eq:fhat}. To be more precise, equip $\widetilde{\mathcal{W}}_K$ with the weighted inner product
	\begin{equation*}
		\inner{\eta,\zeta}_\Psi=\int_\Omega\eta\overline\zeta\abs{\Psi'}^2\,\di x,
	\end{equation*}
	and the induced norm $\norm{\, \cdot \,}_\Psi$, and define
	\begin{equation}\label{eq:weighted-data}
		\widetilde F_K\colon \widetilde{\mathcal{W}}_K\to \ell^2(\Z'\times\Z'),\qquad[\widetilde F_K\eta]_{m,n}=\inner{(F_\Omega\eta)\widehat f_m,\widehat f_n}_{L^2(\partial\Omega)}.
	\end{equation}
	Note that the inner products in~\eqref{eq:weighted-data} are the standard unweighted ones of $L^2(\partial\Omega)$, and the data are measured in the norm of $\ell^2(\Z'\times\Z')$.

	\begin{proposition}\label{prop:weighted}
		For every $K\in\N_0$, the optimal constant in
		\begin{equation*}
			\norm{\eta}_\Psi\leq C\norm{\widetilde F_K\eta}_{\ell^2(\Z'\times\Z')},\qquad\eta\in\widetilde{\mathcal{W}}_K,
		\end{equation*}
		is exactly $C_K^{\mathrm{opt}}$. Moreover, the normal operator $\widetilde N_K=\widetilde F_K^*\widetilde F_K$, with the adjoint defined with respect to $\inner{\, \cdot \, , \, \cdot \,}_\Psi$ and the inner product of $\ell^2(\Z'\times\Z')$, is unitarily equivalent to $N_K$.
	\end{proposition}
	\begin{proof}
		Since the Jacobian determinant of $\Psi$ is $\abs{\Psi'}^2$, the pullback $\mathcal T\eta=\eta\circ\Phi$ is unitary from $(\widetilde{\mathcal{W}}_K,\inner{\, \cdot \, , \, \cdot \,}_\Psi)$ onto $\mathcal{W}_K$. Moreover, the map $\mathcal M$ that takes an $A\in\mathscr{L}_{\textup{HS}}(L^2_\diamond(\partial D))$ to its matrix with respect to the Fourier basis via 
		\begin{equation*}
			[\mathcal{M}A]_{m,n} = \inner{Af_m,f_n}
		\end{equation*}
		is unitary onto $\ell^2(\Z'\times\Z')$. By virtue of~\eqref{eq:elements-Omega}, it thus holds that
		\begin{equation*}
			\widetilde F_K=\mathcal MF_K\mathcal T,\qquad\norm{\eta}_\Psi=\norm{\mathcal T\eta}_{L^2(D)}, \qquad\text{and}\qquad \norm{\widetilde F_K\eta}_{\ell^2(\Z'\times\Z')}=\norm{F_K\mathcal T\eta}_{\mathscr{L}_{\textup{HS}}(L^2_\diamond(\partial D))}
		\end{equation*}
		for all $\eta\in\widetilde{\mathcal{W}}_K$. Hence, the claim on the optimal constant follows from Theorem~\ref{thm:stability}. Furthermore,
		\begin{equation*}
			\widetilde N_K=\mathcal T^*F_K^*\mathcal M^*\mathcal MF_K\mathcal T=\mathcal T^{-1}N_K\mathcal T,
		\end{equation*}
		which proves the unitary equivalence. In consequence, Theorem~\ref{thm:essential} and~\eqref{eq:full-spectrum} also describe the essential spectrum and the whole spectrum of $\widetilde N_K$.
	\end{proof}
	\begin{remark}[Other constant backgrounds]\label{rem:constant}
		If the background conductivity is a constant $\gamma_0>0$ instead of the unit conductivity, then $u_f^{\gamma_0}=\gamma_0^{-1}u_f^1$ and $F_{\gamma_0}=\gamma_0^{-2}F$ by~\eqref{eq:Fgamma}. In consequence, all stability constants of this work are multiplied by $\gamma_0^2$ and the spectra of the normal operators by $\gamma_0^{-4}$. The same conclusions hold on $\Omega$.
	\end{remark}

	\subsection*{AI disclosure}
	
	The authors used ChatGPT 6-Pro, ChatGPT 6.2, and Claude Fable 5.2 to assist with developing and checking mathematical arguments, including finding the optimal stability constant. The authors have verified the mathematical arguments and references and take full responsibility for the article's contents.

	\subsection*{Acknowledgements}
	
	HG is supported by grant 10.46540/3120-00003B from Independent Research Fund Denmark. NH is supported by the Research Council of Finland (Flagship of Advanced Mathematics for Sensing Imaging and Modelling grant 359181).

	\appendix

	\section{A binomial generating identity} \label{app:generating}

	For completeness, we prove the elementary identity used to construct the positive kernels in subsection~\ref{sec:polynomial-estimates}.

	\begin{lemma}\label{lem:generating}
		For every $r\in\N_0$ and $0<s<1$,
		\begin{equation}\label{eq:generating}
			\sum_{m=0}^{\infty}\binom{2m+r}{m}\Bigl(\frac{s}{(1+s)^2}\Bigr)^m
			=\frac{(1+s)^{r+1}}{1-s}.
		\end{equation}
	\end{lemma}
	\begin{proof}
		For $0<z<1/4$, define
		\begin{equation*}
			\mathcal{G}_r(z)=\sum_{m=0}^{\infty}\binom{2m+r}{m}z^m,
		\end{equation*}
		where the series converges absolutely because $\binom{2m+r}{m}\leq 2^{2m+r}$. Because
		\begin{equation*}
			\binom{2m}{m} = 2^{m} \, \frac{(2m-1) (2m - 3) \cdots 3 \cdot 1}{m!} = (-4)^m \, \frac{\bigl(-\tfrac12\bigr)\bigl(-\tfrac32\bigr)\cdots\bigl(-\tfrac{2m-1}{2}\bigr)}{m!} = (-4)^m\binom{-1/2}{m},
		\end{equation*}
      	the binomial expansion~\cite[Eq.~\href{https://dlmf.nist.gov/4.6.E7}{(4.6.7)}]{DLMF}, with exponent $-1/2$ and argument $-4z$, yields 
      	\begin{equation*}
      		\mathcal{G}_0(z) = \sum_{m=0}^{\infty}\binom{2m}{m}z^m = \sum_{m=0}^{\infty}\binom{-1/2}{m}(-4z)^m = \frac{1}{\sqrt{1-4z}}.
      	\end{equation*}
      	Since $\binom{2m+1}{m}=\tfrac12\binom{2m+2}{m+1}$, we also have
		\begin{equation*}
			\mathcal{G}_1(z)=\frac{\mathcal{G}_0(z)-1}{2z}=C(z)\mathcal{G}_0(z) \qquad \text{with}\qquad C(z)=\frac{1-\sqrt{1-4z}}{2z}.
		\end{equation*}
		Pascal's identity~\cite[Eq.~\href{https://dlmf.nist.gov/26.3.E5}{(26.3.5)}]{DLMF} gives $z \mathcal{G}_{r+2}(z) = \mathcal{G}_{r+1}(z) - \mathcal{G}_r(z)$. Together with $C(z) = 1 + zC(z)^2$, this proves inductively that $\mathcal{G}_r(z) = C(z)^r\mathcal{G}_0(z)$ for every $r\in\N_0$. For $z=s/(1+s)^2$ with $0<s<1$, we have $0 < z < 1/4$, $\mathcal{G}_0(z)=(1+s)/(1-s)$ and $C(z)=1+s$, which proves~\eqref{eq:generating}.
	\end{proof}

	\section{Proof of the finite-row estimate}\label{app:finite}
	
	This appendix proves Lemma~\ref{lem:finite-block}. We first establish a coefficient estimate for rational functions and then treat the ranges $0\leq l\leq K$ and $l\geq K$ for Lemma~\ref{lem:finite-block} separately. The coefficient estimate is used only in the latter range. Throughout, denote
	\begin{equation*}
		\delta_K=9\cdot 48^K\frac{(K+1)^K}{K!},
	\end{equation*}
	so that the constant~\eqref{eq:finite-B} satisfies 
	\begin{equation*}
		2B_K^2=\pi(K+1)^2\delta_K^2.
	\end{equation*}
	Recall from~\eqref{eq:p} and~\eqref{eq:A} that
	\begin{equation*}
		(A_lc)_n=-\frac1{n+l}\sum_{k=0}^Ka_{l,k}p_{l,k}(n)c_k,\qquad a_{l,k}=\sqrt{\frac{l+2k+1}{\pi}},\qquad\text{and}\qquad p_{l,k}(n)=\prod_{h=1}^k\frac{n-h}{n+l+h}.
	\end{equation*}

	\subsection{Coefficients of a rational expansion}\label{app:rational-coefficients}

	The following estimate bounds the coefficients of a rational expansion by those of its polynomial numerator. The bound is uniform in the scaling parameter $J$.
	\begin{lemma}\label{lem:rational-coefficients}
		Let $K\in\N_0$, let $J\in\N$ satisfy $J\geq K+1$, and let $d=(d_0,\ldots,d_K)\in\C^{K+1}$. Set
		\begin{equation*}
			\alpha_h=\frac{h-1}{J}\quad \text{for}\quad h\in\{1,\dots,K+1\} \qquad\text{and}\qquad
			\beta_h=1+\frac{h}{J} \quad \text{for}\quad h\in\{1,\dots,K\},
		\end{equation*}
		and define
		\begin{equation*}
			R(x)=\sum_{k=0}^Kd_k\prod_{h=1}^k\frac{x-\alpha_h}{x+\beta_h} \qquad\text{and}\qquad
			E_K(x)=\prod_{h=1}^K(x+\beta_h).
		\end{equation*}
		Write the polynomial $Q(x)=E_K(x)R(x)$ as $Q(x)=\sum_{\nu=0}^Kq_\nu x^\nu$. Then
		\begin{equation*}
			\abs{d_k}\leq3\cdot2^K\sum_{\nu=0}^K\abs{q_\nu},\qquad k\in\{0,\dots,K\}.
		\end{equation*}
		Empty products are understood to equal one.
	\end{lemma}
	\begin{proof}
		Since $J\geq K+1$, the nodes $\alpha_1,\ldots,\alpha_{K+1}$ are distinct points of $[0,1)$ with $\alpha_1=0$, and $1<\beta_h<2$. Set 
		\begin{equation*}
			S=\sum_{\nu=0}^K\abs{q_\nu}.
		\end{equation*}
		We first note that $d_0=R(0)=Q(0)/E_K(0)$ and $E_K(0)\geq1$, so $\abs{d_0}\leq S$. This proves the estimate for $k=0$ and covers the case $K=0$.

		For $k\in\{1,\dots,K\}$, define
		\begin{equation*}
			\varphi_k(x)=\frac{Q(x)}{\prod_{h=k}^K(x+\beta_h)}=R(x)\prod_{h=1}^{k-1}(x+\beta_h).
		\end{equation*}
		Denote by $[\alpha_1,\ldots,\alpha_{k+1}]\varphi_k$ the divided difference of order $k$ at the distinct nodes $\alpha_1,\ldots,\alpha_{k+1}$. The explicit formula~\cite[Eq.~\href{https://dlmf.nist.gov/3.3.E35}{(3.3.35)}]{DLMF} gives
		\begin{equation}\label{eq:divided-difference}
			d_k=(\alpha_{k+1}+\beta_k)[\alpha_1,\ldots,\alpha_{k+1}]\varphi_k.
		\end{equation}
		Indeed, after inserting the definition of $R$, a term with index $k'<k$ becomes a polynomial of degree at most $k-1$, so its divided difference vanishes. A term with $k'>k$ vanishes at all $k+1$ nodes. The term with index $k$ vanishes at the first $k$ nodes and contributes $d_k/(\alpha_{k+1}+\beta_k)$, which proves~\eqref{eq:divided-difference}.
		
		The mean-value formula for divided differences~\cite[Eq.~\href{https://dlmf.nist.gov/3.3.E36}{(3.3.36)}]{DLMF} implies
		\begin{equation}\label{eq:divided-difference2}
			\bigl|[\alpha_1,\ldots,\alpha_{k+1}]\varphi_k\bigr| \leq \frac1{k!}\sup_{x\in[0,1]}\abs{\varphi_k^{(k)}(x)}.
		\end{equation}
		For complex-valued $\varphi_k$, apply the real formula to $\redel(\zeta \varphi_k)$, where $\abs{\zeta}=1$ is chosen so that $\zeta[\alpha_1,\ldots,\alpha_{k+1}]\varphi_k$ is real and nonnegative. Thus the same bound holds without an additional factor.
		
		Applying Leibniz's formula to $\varphi_k(x)=Q(x)\prod_{h=k}^K(x+\beta_h)^{-1}$ and differentiating the monomials of $Q$ gives
		\begin{equation*}
			\frac{\varphi_k^{(k)}(x)}{k!}
			=\sum_{\nu=0}^Kq_\nu\sum_{r=0}^{\min(\nu,k)}\binom{\nu}{r}\frac{x^{\nu-r}}{(k-r)!}\frac{\di^{k-r}}{\di x^{k-r}}\Bigl(\prod_{h=k}^K\frac1{x+\beta_h}\Bigr).
		\end{equation*}
		For each reciprocal factor, the derivative of order $j$, divided by $j!$, is $(-1)^j(x+\beta_h)^{-j-1}$. Thus the normalized derivative of order $k-r$ of the product is a sum over all distributions of $k-r$ derivatives among its $K-k+1$ factors. There are $\binom{K-r}{k-r}$ such terms, and each is bounded in absolute value by $(1+x)^{-(K+1-r)}$ for $x\in[0,1]$, since $\beta_h\geq1$ for $h\in\{k,\dots,K\}$.

		To bound the resulting sum, we use $\binom{K-r}{k-r}\leq 2^{K-r}$, extend the inner sum to $r\in\{0,\dots,\nu\}$, and apply the binomial theorem. Since $1+3x\leq2(1+x)$ and $\nu\leq K$, we obtain
		\begin{align*}
			\frac{\abs{\varphi_k^{(k)}(x)}}{k!}
			&\leq\sum_{\nu=0}^K\abs{q_\nu}\sum_{r=0}^{\min(\nu,k)}\binom{\nu}{r}\binom{K-r}{k-r}\frac{x^{\nu-r}}{(1+x)^{K+1-r}}\\
			&\leq\sum_{\nu=0}^K\abs{q_\nu}\sum_{r=0}^{\nu}\binom{\nu}{r} 2^{K-r}\frac{x^{\nu-r}}{(1+x)^{K+1-r}} \\
			&=\sum_{\nu=0}^K\abs{q_\nu}\frac{2^K}{(1+x)^{K+1}} \sum_{r=0}^{\nu}\binom{\nu}{r} x^{\nu-r} \Bigl(\frac{1+x}{2}\Bigr)^r \\
			&=\sum_{\nu=0}^K\abs{q_\nu}\frac{2^{K-\nu}(1+3x)^\nu}{(1+x)^{K+1}}\leq2^KS, \qquad x\in[0,1].
		\end{align*}
		Combining this bound with~\eqref{eq:divided-difference}, \eqref{eq:divided-difference2} and $\alpha_{k+1}+\beta_k\leq3$ gives $\abs{d_k}\leq3\cdot2^KS$ for $k\in\{1,\dots,K\}$, as claimed.
	\end{proof}

	\subsection{Small angular indices}\label{app:small-indices}

	Here we prove the finite-row estimate using the first $K+1$ rows of $A_l$ and the orthogonality of the Jacobi polynomials.
	\begin{proof}[Proof of Lemma~\ref{lem:finite-block} for $0\leq l\leq K$]
		The vector $c$ can be recovered from the first $K+1$ elements of $A_lc$ by an explicit triangular inversion. To be more precise, the finite series representation~\cite[Eq.~\href{https://dlmf.nist.gov/18.5.E7}{(18.5.7)}]{DLMF} of the Jacobi polynomials, with parameters $(\alpha,\beta)=(l,0)$ and argument $1-2x$, together with the symmetry relation~\cite[\href{https://dlmf.nist.gov/18.6.T1}{Table~18.6.1}]{DLMF}, gives
		\begin{equation*}
			J_k(x)=P_k^{(0,l)}(2x-1)=\sum_{s=0}^kb_{k,s}x^s \qquad\text{with}\qquad b_{k,s}=(-1)^{k-s}\binom{k}{s}\binom{l+k+s}{k}.
		\end{equation*}
		Set $q(x)=\sum_{k=0}^Ka_{l,k}c_kJ_k(x)$. By~\eqref{eq:jacobi}, we have $R^l_{l+2k}(r)=r^lJ_k(r^2)$. Thus, the substitution $x=r^2$ in~\eqref{eq:moment}, with $n=s+1$, gives
		\begin{equation*}
			\int_0^1x^{l+s}J_k(x)\,\di x=\frac{p_{l,k}(s+1)}{s+l+1},\qquad s\in\N_0.
		\end{equation*}
		Multiplying by $a_{l,k}c_k$, summing over $0\leq k\leq K$, and using~\eqref{eq:A}, we obtain
		\begin{equation} \label{eq:ident1}
			\int_0^1q(x)x^{l+s}\,\di x=-(A_lc)_{s+1}.
		\end{equation}
		The orthogonality of the Jacobi polynomials~\cite[\href{https://dlmf.nist.gov/18.3.T1}{Table~18.3.1}]{DLMF}, with parameters $(\alpha,\beta)=(0,l)$ and the substitution $z=2x-1$, gives
		\begin{equation} \label{eq:ident2}
			\int_0^1x^lJ_k(x)J_{k'}(x)\,\di x
			=\frac1{2^{l+1}}\int_{-1}^1(1+z)^lP_k^{(0,l)}(z)P_{k'}^{(0,l)}(z)\,\di z =\frac{\delta_{k,k'}}{l+2k+1},
		\end{equation}
		where $\delta_{k,k'}$ is the Kronecker delta. Evaluating the integral of $x^lq(x)J_k(x)$ over $[0,1]$ in two different ways using the identities \eqref{eq:ident1} and \eqref{eq:ident2}, and equating their results, gives
		\begin{equation*}
			c_k=-\sqrt{\pi(l+2k+1)}\sum_{s=0}^kb_{k,s}(A_lc)_{s+1},\qquad k\in\{0,\dots,K\}.
		\end{equation*}
		Since $\binom{l+k+s}{k}\leq2^{l+k+s}$, we have
		\begin{equation*}
			\sum_{s=0}^k\abs{b_{k,s}}\leq2^{l+k}\sum_{s=0}^k\binom{k}{s}2^s=2^l6^k\leq12^K.
		\end{equation*}
		The Cauchy--Schwarz inequality thus gives
		\begin{equation*}
			\abs{c_k}^2 \leq \pi(l+2k+1)144^K\sum_{n=1}^{K+1}\abs{(A_lc)_n}^2,
		\end{equation*}
		and summing over $k\in\{0,\dots,K\}$ yields
		\begin{equation*}
			\abs{c}^2\leq\pi(K+1)(l+K+1)144^K\sum_{n=1}^{K+1}\abs{(A_lc)_n}^2\leq\pi(K+1)(2K+1)144^K\sum_{n=1}^{K+1}\abs{(A_lc)_n}^2.
		\end{equation*}
		The right-hand side is bounded by that of~\eqref{eq:finite-block} because $(2K+1)<2(K+1)$ and $2\cdot 144^K < \delta_K^2$.
	\end{proof}

	\subsection{Large angular indices}\label{app:large-indices}

	Here the rows of $A_l$ give samples of a rational function. We combine polynomial interpolation with Lemma~\ref{lem:rational-coefficients} and average over disjoint groups of rows.
	\begin{proof}[Proof of Lemma~\ref{lem:finite-block} for $l\geq K$]
		Set $J=l+1$ and $d_k=a_{l,k}c_k/\sqrt J$ for $k\in\{0,\dots,K\}$. Let $\alpha_h$, $\beta_h$, $R$, $E_K$, and $Q$ be as in Lemma~\ref{lem:rational-coefficients}, which applies because $J\geq K+1$. The definitions of $A_l$ and $d_k$ give
		\begin{equation} \label{eq:samples}
			(A_lc)_n=-\frac{R(x)}{\sqrt J(x+1)} \qquad\text{for}\qquad x=\frac{n-1}{J},\qquad n\in\N.
		\end{equation}
		To select the samples used for interpolation, let
		\begin{equation} \label{eq:mNindices}
			m=\Bigl\lceil\frac{J}{K+1}\Bigr\rceil \qquad\text{and}\qquad N=(K+1)m\leq J+K=l+K+1,
		\end{equation}
		and consider, for each $t\in\{0,\ldots,m-1\}$, the row indices and the corresponding nodes
		\begin{equation*}
			n_\iota=\iota m+t+1 \qquad\text{and}\qquad x_\iota=\frac{n_\iota-1}{J},\qquad \iota\in\{0,\dots,K\},
		\end{equation*}
		as well as the quantity 
		\begin{equation*}
			\varepsilon_t=\sqrt J\max_{0\leq \iota\leq K}\abs{(A_lc)_{n_\iota}}.
		\end{equation*}
		The nodes satisfy $0\leq x_\iota<2$ and $\abs{x_\iota-x_{\iota'}}=(m/J)\abs{\iota-\iota'}$, where $J/m\leq K+1$. As $\abs{E_K(x_\iota)}\leq4^K$, it follows from~\eqref{eq:samples} that
		\begin{equation*}
			\abs{Q(x_\iota)}\leq3\cdot4^K\varepsilon_t,\qquad \iota\in\{0,\dots,K\}.
		\end{equation*}
		Write $Q(x)=\sum_{\nu=0}^Kq_\nu x^\nu$ and set 
		\begin{equation*}
			S = \sum_{\nu=0}^K\abs{q_\nu}.
		\end{equation*}
		The Lagrange interpolation formula, applied to the polynomial $Q$ at the distinct nodes $x_0,\ldots,x_K$, gives
		\begin{equation*}
			Q(x)=\sum_{\iota=0}^KQ(x_\iota)\frac{\prod_{h\ne\iota}(x-x_h)}{\prod_{h\ne\iota}(x_\iota-x_h)},
		\end{equation*}
		where both products range over $h\in\{0,\dots,K\}$. For each $\iota$, replacing $x$ by $-x$ in the numerator and multiplying by $(-1)^K$ gives the polynomial $\prod_{h\ne\iota}(x+x_h)$, whose coefficients are nonnegative since all nodes are nonnegative. Its coefficients are thus the absolute values of the corresponding coefficients of the numerator. Evaluating this polynomial at $x=1$ shows that the sum of these absolute values is $\prod_{h\ne\iota}(1+x_h)\leq 3^K$.

		The equal spacing of the nodes also gives
		\begin{equation*}
			\prod_{h\ne\iota}\abs{x_\iota-x_h}=\Bigl(\frac mJ\Bigr)^K\iota!(K-\iota)!.
		\end{equation*}
		The triangle inequality for the coefficients, the preceding bounds, $J/m\leq K+1$, and the identity $\sum_{\iota=0}^K1/(\iota!(K-\iota)!)=2^K/K!$ give
		\begin{align}
			S&\leq\sum_{\iota=0}^K\abs{Q(x_\iota)}\frac{\prod_{h\ne\iota}(1+x_h)}{\prod_{h\ne\iota}\abs{x_\iota-x_h}} \notag\\
			&\leq3\cdot4^K\varepsilon_t\,3^K\Bigl(\frac Jm\Bigr)^K\sum_{\iota=0}^K\frac1{\iota!(K-\iota)!} \notag\\
			&\leq3\cdot24^K\frac{(K+1)^K}{K!}\varepsilon_t. \label{eq:interpolation}
		\end{align}

		Lemma~\ref{lem:rational-coefficients} and~\eqref{eq:interpolation} now yield
		\begin{equation*}
			\abs{d_k}\leq3\cdot2^KS\leq9\cdot48^K\frac{(K+1)^K}{K!}\varepsilon_t=\delta_K\varepsilon_t,\qquad k\in\{0,\dots,K\}.
		\end{equation*}
		Since $J\leq l+2k+1$, the definition of $d_k$ gives $\abs{c_k}\leq\sqrt\pi\abs{d_k}$ for $k\in\{0,\dots,K\}$, and hence
		\begin{equation*}
			\abs{c}^2\leq\pi(K+1)\delta_K^2\varepsilon_t^2\leq\pi(K+1)\delta_K^2J\sum_{\iota=0}^K\abs{(A_lc)_{\iota m+t+1}}^2.
		\end{equation*}
		Finally, sum this estimate over $t\in\{0,\dots,m-1\}$ and divide by $m$. Since the indices $\iota m+t+1$ cover $\{1,\ldots,N\}$ exactly once, we arrive at
		\begin{equation*}
			\abs{c}^2\leq\pi(K+1)\delta_K^2\frac Jm\sum_{n=1}^N\abs{(A_lc)_n}^2\leq2B_K^2\sum_{n=1}^{l+K+1}\abs{(A_lc)_n}^2
		\end{equation*}
		because $J/m\leq K+1$ and $N\leq l+K+1$ by \eqref{eq:mNindices}. This proves~\eqref{eq:finite-block} in the remaining case $l\geq K$.
	\end{proof}

	\bibliographystyle{plain}
\end{document}